\documentclass[11pt,letterpaper]{article}
\usepackage[T1]{fontenc}
\usepackage{needspace}
\usepackage{lmodern,amsmath,amssymb,amsthm,mathtools,microtype,fancyhdr,xcolor}
\usepackage[letterpaper,left=0.99in,right=0.99in,top=0.97in,bottom=0.97in,headheight=15pt,headsep=16pt,footskip=29pt]{geometry}
\definecolor{ink}{HTML}{19324C}
\definecolor{accent}{HTML}{006B61}
\definecolor{slate}{HTML}{465D73}
\usepackage[hypertexnames=false,colorlinks=true,urlcolor=accent,citecolor=accent,linkcolor=ink,bookmarksnumbered=true,pdftitle={Representation of isometries on real Banach lattices with applications to Mazur's rotation problem},pdfauthor={Beata Randrianantoanina}]{hyperref}
\newcommand{\papermsc}{Primary 46B04, 46B42. Secondary 46C15, 46E30, 47B33, 47B92}
\newcommand{\paperkeywords}{Mazur's rotation problem, real Banach lattices, transitivity, almost transitivity, linear isometries, weighted composition operators, disjointness-preserving operators}
\hypersetup{pdfsubject={2020 Mathematics Subject Classification. \papermsc.},
            pdfkeywords={\paperkeywords}}
\newcommand{\lead}[1]{\par\smallskip\noindent{\bfseries\color{ink}#1}\enspace\ignorespaces}
\newcommand{\newsec}[2]{\room{14}\section{#1}\label{#2}}
\newcommand{\go}[2]{\par\hyperref[#1]{\textbf{\ref*{#1}}\enspace #2}\nobreak\dotfill\hyperref[#1]{\pageref*{#1}}\par}
\newcommand{\R}{\mathbb R}\newcommand{\N}{\mathbb N}
\newcommand{\Expect}{\mathbb E}
\newcommand{\one}{\mathbf1}
\DeclareMathOperator{\iso}{Iso}
\DeclareMathOperator{\is}{is}

\newcommand{\spn}{\operatorname{span}}
\newcommand{\esssup}{\operatorname*{ess\,sup}}
\newcommand{\gr}{\mathfrak g}
\newcommand{\DD}{\mathcal D}
\newcommand{\UU}{\mathcal U}

\newcommand{\Op}{\mathcal L}

\newcommand{\C}{\mathbb C}
\newcommand{\supp}{\operatorname{supp}}

\newcommand{\cE}{\mathcal E}

\newcommand{\sgn}{\operatorname{sgn}}
\newcommand{\n}[1]{\lVert #1\rVert}

\newtheoremstyle{tlresult}{6pt plus 1pt minus 2pt}{4pt plus 1pt minus 2pt}
 {\normalfont}{}{\bfseries\color{ink}}{.}{.5em}
 {\thmname{#1}\thmnumber{ #2}\thmnote{ \normalfont\itshape(#3)}}
\theoremstyle{tlresult}
\newtheorem{lemma}{Lemma}[section]
\newtheorem{mainthm}[lemma]{Theorem}

\newtheorem{theorem}[lemma]{Theorem}
\newtheorem{proposition}[lemma]{Proposition}
\newtheorem{corollary}[lemma]{Corollary}

\newtheorem{example}[lemma]{Example}
\newtheorem{remark}[lemma]{Remark}
\newtheorem*{rotationproblem}{Mazur Rotation Problem}

\newtheorem*{problemMR1}{Problem MR1}
\newtheorem*{problemMR2}{Problem MR2}

\numberwithin{equation}{section}

\newcommand{\sumstitle}{Finite sums and proof of Theorem~\ref*{finiteDPO}}
\newcommand{\separationtitle}{Separation of isometries in operator norm and proof of Theorem~\ref*{A}}
\newcommand{\weighttitle}{An invariant Hilbert norm and proof of Theorem~\ref*{H}}

\makeatletter
\renewenvironment{proof}[1][\proofname]{%
 \par\pushQED{\qed}\normalfont\topsep3pt plus 1pt minus 2pt
 \trivlist\item[\hskip\labelsep\itshape #1\@addpunct{.}]\ignorespaces
}{\popQED\endtrivlist\@endpefalse}
\makeatother
\newcommand{\room}[1]{\par\needspace{\ifnum#1>8 8\else#1\fi\baselineskip}}
\newcommand{\doi}[2]{\href{https://doi.org/#1}{#2}}
\AtBeginDocument{%
\setlength{\abovedisplayskip}{8pt plus 1pt minus 2pt}
\setlength{\belowdisplayskip}{8pt plus 1pt minus 2pt}}

\def\N{{\mathbf{N}}}

\def\f2{\mathbb{F}_2}

\newcommand\remove[1]{}

\newcommand{\Om}{\Omega}

\newcommand{\D}{\Delta}

\def \D {\mathcal{D}}
\def \R {\mathbb{R}}

\def \E {\mathbb{E}}

\def \N {\mathbb{N}}

\providecommand{\widebar}[1]{\overline{#1}}
\begin{document}
\pdfbookmark[1]{Abstract}{start}
\markboth{Introduction}{}
\begingroup
\setlength{\parskip}{2pt plus 1pt minus 1pt}

\begin{center}
{\LARGE\bfseries\color{ink}On representation of isometries of real Banach lattices\\[2pt]
with applications to Mazur Rotation Problem\par}
\smallskip

\medskip
{\large Beata Randrianantoanina\par}
\end{center}
\vspace{-14pt}
\begin{abstract}
We prove a representation theorem for isometries on 
 any uniformly convex and uniformly smooth real Banach lattice $X$  whose isometry group is uniformly discrete in the  operator norm. Namely, we prove that every surjective linear isometry on such a lattice $X$ can be represented as a finite sum of  contractive disjointness-preserving operators, where the number of the summands depends only on \(X\). 
 No separability assumption is needed.

 As an application we prove that every separable reflexive transitive real Banach lattice is linearly isometric to a  Hilbert space and 
every almost transitive real Banach lattice (not necessarily separable) that is linearly isomorphic to a Hilbert space has to be linearly isometric to a  Hilbert space. These two results solve the 
Mazur Rotation Problem for the class of real Banach lattices.
\end{abstract}
\begingroup
  \makeatletter
  \renewcommand{\@makefntext}[1]{\noindent#1}
  \makeatother
  \footnotetext[0]{\emph{2020 Mathematics Subject Classification.} \papermsc.\par\noindent
    }
\endgroup
\vspace{-1.5em}

\section{Introduction}\label{introduction}
Unless otherwise specified, all Banach spaces considered in this paper are real.

We denote by 
 \(\iso(X)\)  the group of all surjective linear isometries on a Banach space \(X\). 
  Following tradition, we refer to surjective linear isometries of $X$ as \emph{rotations}. 

Our first main result is a representation theorem for isometries on 
 any uniformly convex and uniformly smooth real Banach lattice $X$. Before the statement we need two definitions.

If $X$ is a Banach lattice, we say that an operator \(L:X\to X\)  \emph{preserves disjointness} if \(|f|\wedge|g|=0\) implies \(|Lf|\wedge|Lg|=0\). 
For a   Banach space \(X\) we define the \emph{isometry separation constant} by
\[
 \is(X)=\inf\{\n{T-S}:T,S\in\iso(X),\ T\ne S\},
\]
where $\n{T-S}$ denotes the operator norm.

\room{10}\begin{mainthm}[Main representation theorem]\label{finiteDPO}
Let \(X\) be a nonzero uniformly convex and uniformly smooth real Banach lattice. Suppose that \(\delta=\is(X)>0\) and put \(N=\lfloor36/\delta^2\rfloor\). Then every \(T\in\iso(X)\) is a sum of at most \(N\) contractive disjointness-preserving operators \(L_j\) on \(X\). Moreover, they may be chosen so that
\[
              \Big\|\bigvee_{j=1}^N |L_j x|\Big\|_X\le\|x\|_X\qquad(x\in X).
\]
\end{mainthm}

Here \(\bigvee\) denotes the lattice supremum. We do not assume that \(X\) is separable or has a weak unit. For separable \(X\) we obtain simultaneous representations of \(T\) and \(T^{-1}\) as finite sums of weighted composition operators on a standard probability space (see Proposition~\ref{rows} and Theorem~\ref{weightedform} for details). 

We apply the representation theorem to Mazur rotation problem. 

A Banach space \(X\) is called  \emph{transitive} if for every \(x,y\) in its unit sphere \(S_X\) there exists a rotation \(T\in \iso(X)\) with \(Tx=y\). $X$ is called \emph{almost transitive} (AT) if for every \(x,y\in S_X\) and every \(\varepsilon>0\) there exists  \(T\in\iso(X)\) with \(\n{Tx-y}<\varepsilon\).

\room{5}The well-known Mazur Rotation Problem was  stated in Banach's 1932 monograph \cite[\emph{Remarques}, Chap.~XI, \S5]{B}.

\begin{rotationproblem}
Is every infinite-dimensional separable transitive Banach space isometric to a Hilbert space?
\end{rotationproblem}

Pe\l czy\'nski and Rolewicz \cite{PeRo} constructed a nonseparable reflexive transitive Banach lattice which is not even isomorphic to a Hilbert space (see \cite[Proposition~9.6.7]{Rol}). Thus separability is essential. Following Cabello S\'anchez \cite[p.~98]{CS1997}, we distinguish two parts of the problem (see also \cite[Problems~1.1, 1.2, and~8.7]{FR} and \cite[\S1.1]{CFR}).

\begin{problemMR1}[The isomorphic part]
Is every separable transitive Banach space linearly isomorphic to a Hilbert space?
\end{problemMR1}

\begin{problemMR2}[The isometric part]
Let \(p\) be an equivalent norm on a Hilbert space \(H\). If \((H,p)\) is transitive (resp.\ almost transitive), is \(p\) necessarily induced by an inner product?
\end{problemMR2}

In Problem~MR1 almost transitivity does not suffice. Indeed, for \(1<p<\infty\), \(p\ne2\), the space \(L_p[0,1]\) is almost transitive \cite{GJK} (see also \cite[Example~2.13]{BR}) and is not isomorphic to a Hilbert space. Problem~MR2 has no separability assumption \cite[Problem~1.4]{CS1997}.

For real Banach lattices we prove the following two results.

\room{4}\begin{mainthm}\label{A}
Every separable reflexive transitive real Banach lattice is linearly isometric to a Hilbert space.
\end{mainthm}

\room{5}\begin{mainthm}\label{H}
Every almost transitive real Banach lattice linearly isomorphic to a Hilbert space is isometric to a Hilbert space. No separability assumption is required.
\end{mainthm}

The proof of Theorem~\ref{A} uses Theorem~\ref{finiteDPO} directly. For Theorem~\ref{H} we use a consequence of Proposition~\ref{rows} which gives simultaneous representations of all the rotations in a countable subgroup of \(\iso(X)\) (Lemma~\ref{matrices}).

These results complement our results for complex 
 Banach lattices  obtained  in \cite{complex}  using different methods.  A vector \(u\ge0\) is a \emph{weak unit} of \(X\) if the only vector disjoint from \(u\) is zero.

\room{9}\begin{mainthm}\label{B}
\mbox{}\vspace{-.6em}
\begin{enumerate}
\renewcommand{\labelenumi}{\textup{(\roman{enumi})}}
\item \cite[Theorem~1.1]{complex} Every infinite-dimensional transitive complex Banach lattice with order-continuous norm and a weak unit is linearly isometric to a Hilbert space. No separability assumption is required.
\item \cite[Corollary~1.2(i)]{complex} Every separable transitive complex Banach lattice with order-continuous norm is isometric to a Hilbert space. In particular, this holds for every separable reflexive transitive complex Banach lattice.
\item \cite[Corollary~1.2(ii)]{complex} Let \((\Omega,\Sigma,\mu)\) be an arbitrary measure space. Every separable transitive complex Banach function ideal on \((\Omega,\Sigma,\mu)\) is isometric to a Hilbert space. In particular, this applies to separable transitive complex K\"othe--Banach spaces. The measure need not be finite or even \(\sigma\)-finite.
\item \cite[Corollary~1.3]{complex} Every almost transitive complex Banach lattice linearly isomorphic to a Hilbert space is isometric to a Hilbert space. Neither separability nor the existence of a weak unit is assumed.
\end{enumerate}
\end{mainthm}

Taken together, Theorems~\ref{A}--\ref{B} answer Problem~MR1 affirmatively for reflexive Banach lattices and both versions of Problem~MR2 for all Banach lattices, real or complex.

The method of \cite{complex} goes back to Lumer's study of isometries of complex function spaces \cite{L1,L2}. It uses the Lie algebra of the rotation group (see \S\ref{separationconstant}). In a complex Banach lattice every band projection \(P\) gives rise to the rotations \(I-P+e^{it}P\), \(t\in\R\), so \(iP\in\gr(X)\). Over the reals we have the change of sign \(I-2P\), but the Lie algebra \(\gr(X)\) may be trivial. When \(\gr(X)\ne\{0\}\), the method of \cite{complex} also gives the following results.

\room{10}\begin{mainthm}[{\cite[Theorem~1.5]{complex}}]\label{Br}
\mbox{}\vspace{-.6em}
\begin{enumerate}
\renewcommand{\labelenumi}{\textup{(\roman{enumi})}}
\item Let \(X\) be an infinite-dimensional transitive real Banach lattice with order-continuous norm, a weak unit, and \(\gr(X)\ne\{0\}\). Then \(X\) is linearly isometric to a Hilbert space.
\item Every separable transitive real Banach lattice \(X\) with order-continuous norm and \(\gr(X)\ne\{0\}\) is isometric to a Hilbert space.
\item Let \(X\) be an almost transitive real Banach lattice with \(\gr(X)\ne\{0\}\). If \(X\) is linearly isomorphic to a Hilbert space, then it is isometric to a Hilbert space.
\end{enumerate}
\end{mainthm}

In view of \cite{complex}, in the present paper  we need only to consider the case \(\gr(X)=\{0\}\) in Theorems~\ref{A} and~\ref{H}.  In \S\ref{reduction} we prove that, with the additional assumptions of Theorems~\ref{A} and~\ref{H}, this implies that the isometries of $X$ are uniformly separated, i.e.  \(\is(X)>0\). This allows us to use our main representation Theorem~\ref{finiteDPO}. 

The methods needed to prove  Theorem~\ref{finiteDPO} can be regarded as, in some sense,  analogous to the methods that Kalton and the author developed in their study of surjective isometries on real rearrangement-invariant function spaces \cite{KRnote,KR} when they essentially developed a real analogue of the very powerful Hermitian operator method from the complex scalars to the reals. This line of research was initiated  by Kalton and Wood \cite{KW}, and builds on work of  Kalton \cite{K78,K84,K93,K}, Kalton and the author \cite{KRnote,KR}, and the author \cite{Diss,Ra}.
Our study of representations of rotations may be viewed as a continuation, in the isometric setting, of Kalton's memoir \cite{K93}, which, in turn, as Kalton says in  \cite[\S1]{K93}, was motivated by the memoir of  Johnson, Maurey, Schechtman, and Tzafriri \cite{JMST}.
 Masty\l o \cite{Mast} developed Kalton's estimates for disjoint vectors. We compare these with the maximum estimate in Theorem~\ref{finiteDPO} in Section~\ref{kernels}.
Given an embedding \(A\) with a left inverse \(B\), Kalton constructs three positive operators from \(A\) and \(B^*\) \cite[\S4]{K93}. One of the alternatives in \cite[Theorem~6.3]{K93} gives atomic representations for these operators. Here we take \(A=T\) and \(B=T^{-1}\). In Proposition~\ref{rows} we obtain representations of \(T\) and \(T^{-1}\) themselves, with a uniform bound on the number of terms at almost every point.

To prove Theorem~\ref{H} we  find an equivalent Hilbert norm invariant under all rotations. Indeed, by almost transitivity such a norm is constant on \(S_X\). In \cite{complex} we give two proofs of Theorem~\ref{B}(iv), one of which is based on the following result.

For \(a\in L_\infty(\mu)\) write \(M_ax=ax\). We call \(M_a\) a \emph{unimodular multiplier} if \(|a|=1\) almost everywhere. In the next theorem \(T^*\) denotes the adjoint with respect to the standard inner product on \(H\).

\room{12}\begin{mainthm}[{\cite[Theorem~1.4]{complex}}]\label{invariantthm}
Let \((\Om,\Sigma,\mu)\) be a nonzero \(\sigma\)-finite measure space and let \(H=L_2(\Om,\mu;\C)\) with its standard norm \(\n{\cdot}_2\). Let \(G\) be a uniformly bounded group of invertible complex linear operators on \(H\) containing all unimodular multipliers. Put \(K=\sup_{T\in G}\n T_{2\to2}\). Then there exists a measurable function \(w\) such that
\begin{equation}\label{eq:unitaryweight}
 K^{-2}\le w\le K^2\quad\text{almost everywhere},\qquad
 T^*M_wT=M_w\quad(T\in G).
\end{equation}
In particular, \(G\) preserves the equivalent Hilbert norm
\(h(x)=\big(\int_\Om |x|^2w\,d\mu\big)^{1/2}\).
\end{mainthm}

In fact, \(M_{\sqrt w}\) conjugates \(G\) to a subgroup of the unitary group of \((H,\n{\cdot}_2)\).

In \cite{Lat} we consider the corresponding question for groups containing all multiplications by signs, that is, all uniformly bounded groups that  induce an equivalent lattice norm.

\room{10}\begin{mainthm}[{\cite[Theorem~2]{Lat}}]\label{signgroup}
Let \(\mu\) be a finite Borel measure on \(\Omega=\{0,1\}^{\N}\), allowing completion and atoms. Let \(G\) be a group of real linear operators on \(L_2(\mu)\) containing multiplication by every measurable sign. Suppose that \(\sup_{T\in G}\n{T}_{2\to2}\le K\), where \(K\ge1\). Then there exists a measurable function \(w\) on \(\Omega\) such that
\[
 K^{-4}\le w\le K^4\quad\text{a.e.},\qquad
 \int_\Omega |Tf|^2 w\,d\mu=\int_\Omega |f|^2w\,d\mu
 \quad(T\in G,\ f\in L_2(\mu)).
\]
\end{mainthm}

For the proof of \cite[Theorem~2]{Lat} we develop a version of Proposition~\ref{rows}, which has weaker conclusions, but also weaker assumptions. When the Lie algebra of the auxiliary lattice norm is trivial, we obtain a representation by weighted compositions without a uniform bound on the number of nonzero terms at a point. For every bounded Borel function \(f\) the sum converges absolutely almost everywhere \cite[\S\S5--8]{Lat}. Preprint of \cite{Lat} is in the final editing stages and will be made public soon.

In \cite{Lat} we turn to  a question of Ferenczi and Rosendal \cite[Problem~8.7]{FR} for lattice norms. Recall that
a norm is called \emph{maximal} if no equivalent norm has a strictly larger group of rotations. Theorem~\ref{signgroup} is the main step in the proof of the following result, which answers this  question for lattice norms.

\room{6}\begin{mainthm}[{\cite[Theorem~1]{Lat}}]\label{latmain}
Let \(X\) be a real or complex Banach lattice linearly isomorphic to a Hilbert space. Then there exists an equivalent Hilbert norm on \(X\) invariant under every member of \(\iso(X)\). In particular, if the given norm of \(X\) is maximal, it is induced by an inner product. No separability assumption is required.
\end{mainthm}

Our proof of Theorem~\ref{H} in the present paper is independent of \cite{Lat}. We deduce that every almost transitive lattice norm \(p\) equivalent to the usual norm on real \(L_2[0,1]\) satisfies
\[
 p(f)^2=\int_0^1 f(t)^2 w(t)\,dt,\qquad w>0\ \text{a.e.},\quad w,1/w\in L_\infty[0,1]
\]
(Corollary~\ref{usual}). 

\room{10}\subsection*{Content of the paper}
\pdfbookmark[2]{Content of the paper}{content}

In Section~\ref{prelim} we recall relevant definitions and  preliminary facts on Banach lattices and their representations as function spaces. As Kalton observes \cite[\S1, last paragraph]{K93}, it is often convenient to work with K\"othe function spaces. The lattices in our three main theorems have order-continuous norm. Lemma~\ref{rep} allows us to represent each principal band in Theorem~\ref{finiteDPO}, and the entire lattice after the reduction in \S\ref{reduction}, on a finite measure space.

Sections~\ref{verify}--\ref{kernels} are devoted to the proof of Theorem~\ref{finiteDPO}. We assume neither transitivity nor almost transitivity.

Our use of norming functionals goes back to Lumer \cite{L1}, \cite[Lemma~5 and Theorem~9]{L2} and Zaidenberg \cite[Theorem~1(b) of the English version]{Z}. For the use of signs see \cite[Theorems~2.4 and~2.6]{KW}, \cite[Lemmas~2 and~3]{Fl}, \cite[Theorems~1 and~2]{KRnote}, and \cite[Theorem~4.3]{KR} (see also \cite[\S5.5]{FJI}, \cite[Proposition~2.8]{Diss}, and \cite[Proposition~3]{Ra}).

In Section~\ref{spectral} we use the value of \(\is(X)\) to compare the reflections \(2P-I\) and \(2Q-I\), where \(P=P_D\) and \(Q=TP_ET^{-1}\). For separable \(X\), Proposition~\ref{local} and finite variation give the simultaneous representations of Proposition~\ref{rows}. In \S\ref{generalcase} we work in the principal band generated by disjoint vectors \(x_1,\ldots,x_k\) and their images under \(T\). We prove that \(\bigwedge_{j=1}^k|Tx_j|\ne0\) implies \(k\le N\). From this we deduce Theorem~\ref{finiteDPO}.

Section~\ref{lift} begins with a common reduction for Theorems~\ref{A} and~\ref{H}. If either result fails, we may take a separable, uniformly convex, and uniformly smooth counterexample \(X\) with \(\gr(X)=\{0\}\). We prove 
that then we would have \(\gr(X_\UU)=\{0\}\) for every free ultrafilter \(\UU\) on \(\N\), 
which, by Lemma~\ref{smallrot},  would imply that \(\is(X)>0\). This allows us to use Theorem~\ref{finiteDPO} and leads to a quick and natural proof of Theorem~\ref{A} (see Proposition~\ref{disjoint}).
 
For Theorem~\ref{H}, we use Lemma~\ref{matrices} in Section~\ref{weight} to find a single change of measure for which \(T^{-1}\) is the Hilbert space adjoint of \(T\) for every rotation \(T\) (Proposition~\ref{weightprop}).

{\bf AI Disclosure.} The author used ChatGPT Astra 6.3 intensively during the work on this project. Astra 6.3 was used to do most of the computations, including conceptual computations, within the paper. However, the overall direction of this study, including ideas of how to overcome roadblocks along the way and providing most of the relevant literature, is due to the author. She found Astra 6.3 to be an excellent tool to explore various possible approaches to the problems, but at no point of this research has AI ``taken over''~-- it required multiple prompts and suggestions on what directions to investigate. AI has suggested some, but not most, of the bibliographical references. It was also helpful, but not independent, in writing and editing the text of the paper. Overall, I acknowledge that the use of the AI tool has sped up my work on this project significantly, but my role was not reduced to just writing one prompt and obtaining the answer the next morning~-- research on this project required long ``discussions'' with the AI model and a lot of mathematical ideas from the author. In particular, the main methods used in this project build on prior work of the author. I take full responsibility for the content of this paper.

{\bf Acknowledgements.} The author gratefully acknowledges partial support of this work by a grant of access to OpenAI models through the ChatGPT for Academic Researchers program.

\Needspace{15\baselineskip}
\hypertarget{guide}{}\subsection*{Contents}
\setlength{\parskip}{1pt plus .5pt minus .5pt}
\go{introduction}{Introduction}
\go{prelim}{Preliminaries}
\go{verify}{Finite variation of rotations and their adjoints}
\go{spectral}{Two reflections and a local spectral estimate}
\go{kernels}{\sumstitle}
\go{lift}{\separationtitle}
\go{weight}{\weighttitle}
\hyperref[refs]{References}\dotfill\pageref{refs}

\smallskip
\noindent\hyperref[ex:twosummands]{\textit{A lattice isomorphic to \(L_2\) with a rotation that does not preserve disjointness} (Example~\ref*{ex:twosummands})}\dotfill\pageref{ex:twosummands}\par
\noindent\hyperref[proofrepresentation]{\textit{Proof of Theorem~\ref*{finiteDPO}}}\dotfill\pageref{proofrepresentation}\par
\noindent\hyperref[disjoint]{\textit{Disjoint vectors and transitivity} (Proposition~\ref*{disjoint})}\dotfill\pageref{disjoint}\par
\noindent\hyperref[proofreal]{\textit{Proof of Theorem~\ref*{A}}}\dotfill\pageref{proofreal}\par
\noindent\hyperref[matrices]{\textit{A simultaneous representation on countable classes} (Lemma~\ref*{matrices})}\dotfill\pageref{matrices}\par
\noindent\hyperref[proofhilbert]{\textit{Proof of Theorem~\ref*{H}}}\dotfill\pageref{proofhilbert}\par

\endgroup

\newsec{Preliminaries}{prelim}

Throughout the paper we use the standard terminology and notation of the theory of Banach spaces and Banach lattices. For background and undefined terms we refer the reader to \cite{AB,FJI,FJII,JL,LT,LZ,MN,PR}.

\subsection{Isometric characterization of Hilbert spaces}\label{parallelogram}

We recall the well-known characterization of inner product spaces due to Jordan and von Neumann \cite{JvN} (see also \cite[\S1, (1.1)]{Am}). A real or complex Banach space \(X\) is isometric to a Hilbert space if and only if its norm satisfies the \emph{parallelogram law}
\[
 \|x+y\|^2+\|x-y\|^2=2\|x\|^2+2\|y\|^2\qquad(x,y\in X).
\]

\subsection{Bands and function space representations}\label{models}
All spaces in the remainder of this paper are real, unless explicitly complexified. We write \(x\perp y\) if \(|x|\wedge |y|=0\) and denote by \(D^d\) the set of vectors disjoint from all the elements of \(D\). In a lattice with order-continuous norm every closed ideal is a band and every band \(D\) is the range of the band projection onto \(D\) along \(D^d\) (see \cite[Lemma~2.4]{complex}). The band projections commute and \(I-2P\) is a rotation for every band projection \(P\). A positive vector \(u\) is a weak unit if \(\{u\}^{dd}=X\).

Recall that every nonzero separable Banach lattice has a weak unit \cite[Corollary~1.28]{PR} and every reflexive Banach lattice has order-continuous norm \cite[Theorem~1.b.16]{LT}.

As in \cite[\S2.2]{complex}, a Banach function lattice \(X\) is an ideal of measurable functions modulo equality almost everywhere, with a complete norm such that \(|y|\le|x|\) and \(x\in X\) imply \(y\in X\) and \(\n y\le\n x\).

\room{12}\begin{lemma}[Function space representation and duality]\label{rep}
Let \(X\) be a nonzero real Banach lattice with order-continuous norm and a weak unit \(u\). Then there exists a finite measure space \((\Om,\Sigma,\mu)\) on which \(X\) and its norm dual \(X^*\) are represented lattice isometrically as function space ideals containing \(\one\), with \(u=\one\) and
\[
 \phi(x)=\int_\Om x\phi\,d\mu,\qquad
 \int_\Om |x\phi|\,d\mu<\infty\qquad(x\in X,\ \phi\in X^*).
\]
Moreover, one may prescribe any strictly positive \(\psi\in X^*\) to be represented by \(\one\), in which case \(\mu(A)=\psi(P_Au)\). Simple functions are dense in \(X\). If \(X\) is reflexive, then \(X^*\) also has order-continuous norm and simple functions are dense in \(X^*\).
\end{lemma}
\begin{proof}
For the representation see \cite[Lemma~2.2]{complex}, \cite[Theorem~1.b.14]{LT}, and \cite[Theorem~1.29]{PR}. To use the normalized form, take \(u/\n u\) and \(\n u\,\psi/\psi(u)\). Divide the representing functions of vectors by \(\n u\) and multiply the probability measure by \(\psi(u)\). Then \(u\) is represented by \(\one\) and integration represents \(\psi\).

If \(|h|\le|\phi|\), then \(\int |xh|\,d\mu\le\int |x\phi|\,d\mu=\phi(|x|\sgn\phi)\le\n\phi\,\n x\). Thus the dual is a function space ideal. Testing on indicators identifies positivity with pointwise positivity almost everywhere. Density follows by truncation and uniform approximation in either space with order-continuous norm. For \(X^*\) this applies in particular when \(X\) is reflexive.
\end{proof}

In Lemma~\ref{rep} the choices of \(u\) and \(\psi\) need not be related by a norming condition.

In the representation of Lemma~\ref{rep}, the inclusions \(L_\infty(\mu)\subseteq V\subseteq L_1(\mu)\) are continuous for \(V=X,X^*\). Indeed, domination by constants gives the first inclusion, and
\[
 \n x_1\le\n{\one}_{X^*}\n x_X,\qquad \n h_1\le\n{\one}_X\n h_{X^*}.
\]
If \(X\) is smooth, write \(Jx\) for the unique functional with \(Jx(x)=\n x^2=\n{Jx}^2\), including \(J0=0\).

We recall the following properties of the normalized duality map. For the choice of measure see the remark following \cite[Theorem~1.b.14]{LT}, and for the continuity of \(J\) see \cite[\S7]{JL}.

We write \(P_Ax=\one_A x\) and \(M_bx=bx\) for bounded measurable \(b\).

\begin{lemma}[The normalized duality map]\label{normalized}
Let \(X\) be a real reflexive, smooth, strictly convex Banach lattice. Then for all \(T\in\iso(X)\) and \(x\in X\) we have \(J(Tx)=(T^{-1})^*Jx\). In any function space representation in which \(X,X^*\) are ideals paired by integration, we have
\[
 J(\epsilon x)=\epsilon Jx\quad\text{for every measurable sign }\epsilon,
 \qquad \sgn Jx=\sgn x\quad\text{almost everywhere}.
\]
If \(u\) is a normalized weak unit of \(X\), we may take \(\mu(A)=Ju(P_Au)\) in Lemma~\ref{rep}, so that \(u=\one\) and \(J\one=\one\). Then, for \(V=X,X^*\), the inclusions \(L_\infty(\mu)\subseteq V\subseteq L_1(\mu)\) have norm one. If \(X\) is uniformly smooth, then \(J\) is norm-to-norm continuous.
\end{lemma}

For the representation on the Cantor group see Kalton \cite[\S2, before Lemma~2.1, and Proposition~2.2]{K93} and the earlier discussion preceding Lemma~6.3 in \cite{JMST}. We include a short proof to make it clear that the representation preserves \(\one\) and the integral pairing.

\room{10}\begin{lemma}[Cantor set representation]\label{binary}
Let \(X\) be a separable real Banach function lattice with order-continuous norm on a probability space \((S,\mathcal B,\lambda)\), with \(\one\in X\). Then \(X\) can be represented lattice isometrically on \(\Om=\{0,1\}^{\N}\) with a Borel probability measure \(\mu\), completed modulo null sets. If \(\lambda\) is nonatomic, so is \(\mu\). The identification preserves \(\one\) and the integral pairing. In particular, if \(X\) is smooth and \(J\one=\one\) in the given representation, then the same holds in the new one.
\end{lemma}
\begin{proof}
Choose a sequence \((\one_{A_n})\) dense in the set of indicators in \(X\). For any \(A\in\mathcal B\) choose \(n_k\) so that \(\sum_k\n{\one_A-\one_{A_{n_k}}}_X<\infty\). The sum in \(X\) of the absolute differences dominates every partial sum almost everywhere. Thus \(\one_{A_{n_k}}\to\one_A\) almost everywhere, and the sets \(A_n\) generate \(\mathcal B\) modulo null sets. Put
\[
 \pi(s)=(\one_{A_n}(s))_{n\ge1},\qquad \mu(B)=\lambda(\pi^{-1}(B)).
\]
Pullback by \(\pi\) therefore identifies the measure algebras and preserves nonatomicity. On the ideal of functions \(f\) for which \(f\circ\pi\in X\) take the norm \(\n{f\circ\pi}_X\). Pullback preserves \(\one\) and the integral of every integrable product, whence also the assertion about \(J\one\).
\end{proof}

For a nonzero separable reflexive, smooth, strictly convex \(X\), Lemmas~\ref{rep}--\ref{binary} give this model with \(J\one=\one\). Thus both inclusions \(L_\infty\subseteq X\subseteq L_1\) have norm one. We shall use the cylinder partitions, but need no assumption on the measures of the two successors of a cylinder.

\subsection{The Lie algebra and the separation constant}\label{separationconstant}
For a nonzero real Banach space \(X\) the \emph{Lie algebra of the rotation group} is
\[
 \gr(X)=\{B\in\Op(X): e^{tB}\in\iso(X)\text{ for every }t\in\R\}.
\]
Here \(\Op(X)\) denotes the space of bounded linear operators on \(X\). By invariance of the operator norm under multiplication by rotations, the isometry separation constant satisfies
\[
 \is(X)=\inf\{\n{T-I}:T\in\iso(X),\ T\ne I\}=\inf\{\n{T-S}:T,S\in\iso(X),\ T\ne S\}.
\]
Thus \(\is(X)>0\) if and only if \(\iso(X)\) is discrete in the operator norm topology. In this case \(\gr(X)=\{0\}\), since for \(B\in\gr(X)\) the map \(t\mapsto e^{tB}\) is norm continuous and hence constant.

\newsec{Finite variation of rotations and their adjoints}{verify}
\begingroup
\setlength{\parskip}{1.5pt plus 1pt minus 1pt}
\setlength{\abovedisplayskip}{6pt plus 2pt minus 2pt}
\setlength{\belowdisplayskip}{6pt plus 2pt minus 2pt}

The measure space on which \(X\) may originally be given need not be finite or even \(\sigma\)-finite. Throughout this section we use the function space representation of \(X\) on \((\Om,\Sigma,\mu)\) given by Lemma~\ref{rep}, in which \(\one\) belongs to both \(X\) and \(X^*\), and the duality pairing is integration. In particular, \(\mu(\Om)=\langle\one,\one\rangle<\infty\).

For a bounded operator \(L\) on \(X\) or \(X^*\) and a measurable set \(E\), put
\begin{equation}\label{eq:variation}
 v_L(E)=\esssup_{\pi}\sum_{D\in\pi}|L\one_D|,\qquad v_L=v_L(\Om),
\end{equation}
where \(\pi\) ranges over the finite measurable partitions of \(E\). Thus \(v_L(E)\) is a function on \(\Om\) with values in \([0,\infty]\).
The essential supremum is realized by an increasing sequence of sums. Indeed, a countable subfamily suffices on a finite measure space, as is seen by taking countable essential unions of the upper level sets for all rational levels. Now take successive common refinements.

\room{7}We will prove that if \(X\) is reflexive, smooth, and strictly convex with \(\gr(X)=\{0\}\), then for every \(T\in\iso(X)\) the four variations \(v_T\), \(v_{T^{-1}}\), \(v_{T^*}\), and \(v_{(T^{-1})^*}\) are finite almost everywhere (Proposition~\ref{prop:variation}). 

We first compare the signed sums representing \(T(\eta f)\) and \((T^{-1})^*(\eta Jf)\) for a measurable sign \(\eta\) (Lemma~\ref{lem:signs}). We then use \(\gr(X)=\{0\}\) to show that the functions \(w_f\) defined in \eqref{eq:wf} in terms of the norming functionals \(Jf\) and \(J\one\) generate \(\Sigma\) modulo null sets (Lemma~\ref{lem:generating}).
\par\endgroup

\room{12}\subsection{Comparison of two finite sums}
\begingroup
\setlength{\abovedisplayskip}{5pt plus 1pt minus 2pt}
\setlength{\belowdisplayskip}{5pt plus 1pt minus 2pt}
\setlength{\parskip}{2pt plus 1pt minus 1pt}
\begin{lemma}[Comparison of signed sums]\label{lem:signs}
For each \(n\), let \((a_{n,i})_{i=1}^{m_n}\) and \((b_{n,i})_{i=1}^{m_n}\) be two finite sequences of real numbers of the same length. All sums below are over \(1\le i\le m_n\). Suppose that for every \(n\) and every choice of signs \(\eta_i\),
\begin{equation}\label{eq:sgn}
 \sgn\Big(\sum_i\eta_i a_{n,i}\Big)=\sgn\Big(\sum_i\eta_i b_{n,i}\Big).
\end{equation}
Assume also that
\[
 L_n=\sum_i|a_{n,i}|\longrightarrow\infty,\qquad
 \sup_n\sum_i\bigl(a_{n,i}^2+b_{n,i}^2\bigr)<\infty .
\]
Put \(\sigma_{n,i}=1\) if \(a_{n,i}\ge0\) and \(\sigma_{n,i}=-1\) otherwise. For \(L_n>0\), set \(\lambda_n=L_n^{-1}\sum_i\sigma_{n,i}b_{n,i}\).

Suppose that the signs \(\epsilon_{n,i}\) can be chosen so that the sums
\[
 M_n=\sum_i\epsilon_{n,i}a_{n,i},\qquad N_n=\sum_i\epsilon_{n,i}b_{n,i}
\]
are eventually constant, say \(M_n=M\) and \(N_n=N\) for all sufficiently large \(n\). Then \(N=0\) if \(M=0\), and \(\lambda_n\to N/M>0\) if \(M\ne0\). In particular, \(N/M\) is the same for all such choices of signs for which \(M\ne0\).
\end{lemma}
\begin{proof}
We suppress the first index in \(a_{n,i}\), \(b_{n,i}\), \(\epsilon_{n,i}\), and \(\sigma_{n,i}\). Take \(n\) large enough that \(L_n>0\), \(M_n=M\), and \(N_n=N\). The case \(M=0\) follows from the sign assumption. Otherwise, reversing all signs if necessary, we may assume that \(M,N>0\).

Fix \(d>0\). Independently for each \(i\), replace \(\epsilon_i\) by \(-\sigma_i\) with probability \(p_n=d/(L_n+d)\). Denote the resulting sums by \(A_n\) and \(B_n\), respectively. Then
\[
 \Expect A_n=(1-p_n)(M-d),\qquad
 \Expect B_n=(1-p_n)(N-d\lambda_n).
\]
Indeed \(p_n L_n=(1-p_n)d\). A change in the \(i\)-th summand is at most \(2|a_i|\) or \(2|b_i|\), respectively. By independence,
\[
 \operatorname{Var}(A_n)+\operatorname{Var}(B_n)
       \le4p_n\sum_i(a_i^2+b_i^2)\longrightarrow0.
\]
If \(0<d<M\), then \(\Expect A_n\to M-d>0\). By the sign assumption and Chebyshev's inequality, \(\mathbb P(B_n>0)=\mathbb P(A_n>0)\to1\). Hence \(\liminf_n\Expect B_n\ge0\). Indeed, if \(\Expect B_n\le-c<0\) along a subsequence, then along that subsequence \(\mathbb P(B_n>0)\le\mathbb P(|B_n-\Expect B_n|\ge c)\le\operatorname{Var}(B_n)/c^2\to0\). Since \(p_n\to0\), the formula for \(\Expect B_n\) gives \(\limsup_n\lambda_n\le N/d\). Similarly, if \(d>M\), then \(\mathbb P(B_n<0)\to1\), so \(\limsup_n\Expect B_n\le0\) and \(\liminf_n\lambda_n\ge N/d\). Letting \(d\) tend to \(M\) from both sides gives \(\lambda_n\to N/M\).
\end{proof}
\endgroup

\begingroup
\setlength{\parskip}{2pt plus 1pt minus 1pt}
\setlength{\abovedisplayskip}{6pt plus 2pt minus 2pt}
\setlength{\belowdisplayskip}{6pt plus 2pt minus 2pt}
\room{16}\subsection{Conditional expectation operators}\label{common}
Let \(X\) be a reflexive, smooth, strictly convex real Banach lattice represented on \((\Om,\Sigma,\mu)\) as in Lemma~\ref{rep}. We do not assume that \(J\one=\one\). Put \(d\nu=(J\one)\,d\mu\). By Lemma~\ref{normalized}, \(J\one>0\) almost everywhere, so the finite measures \(\nu\) and \(\mu\) are mutually absolutely continuous. Moreover, \(X\) is continuously included in \(L_1(\nu)\), since
\[
                  \int_\Om |h|\,d\nu=J\one(|h|)\le\|J\one\|_{X^*}\|h\|_X\qquad(h\in X).
\]

For each positive simple function \(f\) bounded away from zero, put
\begin{equation}\label{eq:wf}
             r_f=\frac{Jf}{(J\one)f},\qquad w_f=\frac{r_f}{1+r_f}.
\end{equation}
By Lemma~\ref{normalized}, \(Jf>0\) almost everywhere. Thus \(0<w_f<1\) almost everywhere, and \(r_{\one}=1\). The function \(w_f\) is the same as in \cite[\S2.4, (2.4)]{complex} with \(\phi_f=Jf\). Since \(r_f=w_f/(1-w_f)\), the families \((r_f)\) and \((w_f)\) generate the same \(\sigma\)-algebra.

For a sub-\(\sigma\)-algebra \(\mathcal B\) of \(\Sigma\), denote by \(\E^\nu_{\mathcal B}\) the \emph{conditional expectation operator} with respect to \(\nu\). For \(h\in L_1(\nu)\), \(\E^\nu_{\mathcal B}h\) is the unique \(\mathcal B\)-measurable function in \(L_1(\nu)\), up to equality almost everywhere, such that
\[
                  \int_B \E^\nu_{\mathcal B}h\,d\nu=\int_B h\,d\nu
                  \qquad(B\in\mathcal B).
\]
The operator \(\E^\nu_{\mathcal B}\) is a positive projection of norm one on each \(L_p(\nu)\), \(1\le p\le\infty\). On \(L_2(\nu)\) it is the orthogonal projection onto the subspace of \(\mathcal B\)-measurable functions.

It is known that conditional expectation operators also have norm one on every rearrangement-invariant K\"othe function space over a nonatomic finite measure space \((\Om,\Sigma,\nu)\) (cf.~\cite[Chap.~II, Theorems~2.7 and~4.8]{BS} and \cite[Theorem~2.a.4]{LT}).
However, even on a reflexive, smooth, strictly convex Banach function lattice a conditional expectation operator need not be contractive or even bounded (see \cite[Examples~2.5--2.7]{LvN}). We therefore prove contractivity for the particular conditional expectation used below.

\room{12}
\begin{lemma}[Contractivity of a conditional expectation]\label{lem:generating}
Let \(X\) be a reflexive, smooth, strictly convex real Banach lattice represented on \((\Om,\Sigma,\mu)\) as in Lemma~\ref{rep}. Set \(d\nu=(J\one)\,d\mu\) and define \(w_f\) by \eqref{eq:wf}. Let
\[
  \mathcal A=\sigma\bigl(w_f : f\text{ is a positive simple function bounded away from zero}\bigr),
\]
completed modulo null sets. Then the conditional expectation \(\E^\nu_{\mathcal A}\) is contractive on \(X\). Moreover, if \(\gr(X)=\{0\}\), then \(\mathcal A=\Sigma\) modulo null sets.
\end{lemma}

\begin{proof}[Proof of Lemma~\ref{lem:generating}]
Write \(\E=\E^\nu_{\mathcal A}\). Let \(h\ge0\) be bounded. If \(z\) is a positive \(\mathcal A\)-measurable simple function bounded away from zero, then by \eqref{eq:wf} the function \(u=Jz/(J\one)=zr_z=zw_z/(1-w_z)\) is \(\mathcal A\)-measurable and
\(\int u\,d\nu=\int Jz\,d\mu=(Jz)(\one)<\infty\). Testing the defining identity of \(\E\) against \(u\wedge m\) and letting \(m\to\infty\) gives \((Jz)(\E h)=\int u\E h\,d\nu=\int uh\,d\nu=(Jz)(h)\), since \(h,\E h\) are bounded. Thus
\[
 \n z^2=(Jz)(h)+(Jz)(z-\E h)\le\n z\big(\n h+\n{z-\E h}\big).
\]
Take \(z_n=(\lfloor n\E h\rfloor+1)/n\). These simple functions satisfy \(z_n\ge1/n\) and \(0<z_n-\E h\le1/n\), even where \(\E h=0\). Thus \(\n{z_n-\E h}\le\n{\one}/n\). Dividing by \(\n{z_n}>0\) and passing to the limit gives \(\n{\E h}\le\n h\).

For bounded signed \(h\) use \(|\E h|\le \E|h|\). The contraction extends by density to \(X\). Its extension agrees with \(\E\) by the continuous inclusion \(X\subseteq L_1(\nu)\) and contractivity of \(\E\) on \(L_1(\nu)\).

For the second assertion, suppose \(\gr(X)=\{0\}\). If \(\mathcal A\) is proper, choose \(D\in\Sigma\) such that \(\E\one_D\ne\one_D\). Put \(B=\E P_D-P_D\E\). Then \(B\) is bounded on \(X\) and \(B\one=\E\one_D-\one_D\ne0\). On \(L_2(\nu)\) it is skew-adjoint, since \(\E,P_D\) are orthogonal projections. Moreover \(B\) commutes with all bounded \(\mathcal A\)-measurable multipliers. For \(x=\epsilon f\), where \(\epsilon\) is a measurable sign and \(f\) is a positive simple function bounded away from zero, we have \(Jx=(J\one)r_fx\). Thus
\[
                 \int (r_f\wedge m)\,x Bx\,d\nu=0 .
\]
Indeed \((r_f\wedge m)B\) is skew-adjoint on \(L_2(\nu)\). As \(Bx\) is bounded and \(Jx\) is integrable with respect to \(\mu\), dominated convergence gives \(Jx(Bx)=0\).

Consequently \(\|(I+tB)x\|\ge\|x\|\) for every real \(t\) and all such \(x\), by evaluation against \(Jx\). These vectors are dense in \(X\), so the inequality holds on \(X\). Iterating with \(t/n\) and passing to the limit gives \(\|e^{tB}x\|\ge\|x\|\). Applying this to \(e^{tB}x\) with \(-t\) gives equality. Thus \(0\ne B\in\gr(X)\), a contradiction.
\end{proof}

\par\endgroup

\subsection{The four variations}
\begingroup
\setlength{\abovedisplayskip}{5pt plus 1pt minus 2pt}
\setlength{\belowdisplayskip}{5pt plus 1pt minus 2pt}
\setlength{\parskip}{1.5pt plus 1pt minus 1pt}
\begin{proposition}\label{prop:variation}
Let \(X\) be a reflexive, smooth, strictly convex real Banach lattice represented as in Lemma~\ref{rep}. If \(\gr(X)=\{0\}\), then for every \(T\in\iso(X)\) the four functions
\[
                      v_T,\quad v_{T^{-1}},\quad v_{T^*},\quad v_{(T^{-1})^*}
\]
are finite almost everywhere.
\end{proposition}
\begin{proof}
Write \((\Om,\Sigma,\mu)\) for the measure space in Lemma~\ref{rep}. Put \(S=(T^{-1})^*\), \(Z=\{v_T=\infty\}\), and \(T_Z=P_ZT\). We will prove that \(T_Z\) preserves disjointness. Notice that \(Z\) depends only on \(T\).

\lead{Two choices of signs.}Fix a positive simple function \(f\) bounded away from zero and two measurable signs \(\epsilon,\epsilon'\). Choose refining finite partitions \(\pi_n\) such that the sums in \eqref{eq:variation} increase to \(v_T\) almost everywhere, and such that \(f,\epsilon,\epsilon'\) are constant on each cell. Indeed, by finiteness of the measure a countable subfamily suffices to realize the essential supremum, as observed after \eqref{eq:variation}. Take successive common refinements, including the level sets of \(f\), \(\epsilon\), and \(\epsilon'\).

For \(D\in\pi_n\) put \(a_D=T(f\one_D)\) and \(b_D=S((Jf)\one_D)\). Given signs \(\eta_D\in\{-1,1\}\), put \(\eta=\sum_{D\in\pi_n}\eta_D\one_D\). For almost every \(t\in\Om\), the signed sums corresponding to \(f\) and \(Jf\) are
\[
 \begin{aligned}
  \sum_{D\in\pi_n}\eta_D a_D(t)&=T(\eta f)(t),\\
  \sum_{D\in\pi_n}\eta_D b_D(t)&=S(\eta Jf)(t)=J(T(\eta f))(t).
 \end{aligned}
\]
Indeed, Lemma~\ref{normalized} gives \(J(\eta f)=\eta Jf\) and \(J(T(\eta f))=S(J(\eta f))\). Since \(\sgn Jx=\sgn x\) almost everywhere by the same lemma, the two sums satisfy \eqref{eq:sgn}. There are only finitely many choices of the signs \(\eta_D\) for each \(n\), so one null set suffices for all \(n\) and all these choices. Since \(f\ge c>0\) is constant on each cell of \(\pi_n\), for almost every \(t\in Z\) we have
\[
 \sum_{D\in\pi_n}|a_D(t)|\ge c\sum_{D\in\pi_n}|T\one_D(t)|\longrightarrow\infty .
\]

The use of both \(T\) and \(S\) here parallels that of \(A\) and \(B^*\) in \cite[Lemma~4.2]{K93}. The additional information we have for rotations is the agreement of the signs of the two sums for \emph{every} choice of the \(\eta_D\).

\lead{A common subsequence.}Let the \(\eta_D\) be independent symmetric random signs. Applying the scalar Rademacher estimate to the two signed sums above and integrating gives
\[
\begin{aligned}
 \int\Big(\sum_{D\in\pi_n} a_D^2\Big)^{1/2}\,d\mu
 &\le\sqrt3\,\Expect\|T(\eta f)\|_1
 \le\sqrt3\,\|\one\|_{X^*}\|f\|_X,\\
 \int\Big(\sum_{D\in\pi_n} b_D^2\Big)^{1/2}\,d\mu
 &\le\sqrt3\,\Expect\|S(\eta Jf)\|_1
 \le\sqrt3\,\|\one\|_X\|Jf\|_{X^*}.
\end{aligned}
\]
Indeed, for a scalar Rademacher sum \(R\), expansion gives \(\Expect R^4\le3(\Expect R^2)^2\). Hölder's inequality gives \(\Expect R^2\le(\Expect|R|)^{2/3}(\Expect R^4)^{1/3}\), hence \((\Expect R^2)^{1/2}\le\sqrt3\,\Expect|R|\). The last inequalities use \(T\in\iso(X)\) and \(S\in\iso(X^*)\).

Apply Fatou's lemma to the \emph{sum} of the two integrands. Its lower limit is finite almost everywhere, so the two square functions are bounded along the \emph{same} subsequence. More precisely, for almost every \(t\) there exists a subsequence \((n_k)\), depending on \(t\), \(f\), \(\epsilon\), and \(\epsilon'\), such that
\[
 \sup_k\sum_{D\in\pi_{n_k}}\bigl(a_D(t)^2+b_D(t)^2\bigr)<\infty .
\]

\lead{The proportionality on \(Z\).}For each measurable sign \(\eta\) put \(u_\eta=T_Z(\eta f)\) and \(v_\eta=P_ZS(\eta Jf)\). Fix \(t\in Z\) outside the exceptional sets above. For \(\eta\in\{\epsilon,\epsilon'\}\), the two signed sums on every partition \(\pi_{n_k}\) equal \(u_\eta(t)\) and \(v_\eta(t)\), respectively. Thus the sums in Lemma~\ref{lem:signs} are independent of \(k\), with \(M=u_\eta(t)\) and \(N=v_\eta(t)\). They vanish together. When \(u_\eta(t)\ne0\), the lemma gives \(v_\eta(t)/u_\eta(t)=\lim_k\lambda_{n_k}>0\). For each \(k\), the number \(\lambda_{n_k}\) depends only on the two finite sequences \((a_D(t))_{D\in\pi_{n_k}}\) and \((b_D(t))_{D\in\pi_{n_k}}\), so the limit is the same for \(\epsilon\) and \(\epsilon'\). Hence
\[
                 v_\epsilon u_{\epsilon'}=v_{\epsilon'}u_\epsilon
                      \quad\text{a.e.}
\]
The supports of the \(u_\epsilon\) have essential union \(Z\). Indeed, the signs span the simple functions, multiplication by \(f\) is invertible on \(X\), and \(T\) is onto. Thus the vectors \(T_Z(f\epsilon)\) span a dense subspace of \(P_ZX\).

Choose signs \(\epsilon_j\), \(j\ge1\), so that \(\bigcup_j\operatorname{supp}u_{\epsilon_j}=Z\) modulo null sets. On the part of the \(j\)-th support not covered before, take \(\lambda_f=v_{\epsilon_j}/u_{\epsilon_j}\). Then \(\lambda_f\) is finite and strictly positive almost everywhere on \(Z\). Extend it by zero off \(Z\). For each fixed \(\epsilon\), the preceding identity with \(\epsilon'=\epsilon_j\) gives \(v_\epsilon=\lambda_f u_\epsilon\) almost everywhere, since only countably many comparisons are needed.

By linearity, for every simple function \(h\) we have
\begin{equation}\label{eq:mult}
             P_Z S((Jf)h)=\lambda_f T_Z(fh).
\end{equation}
For bounded measurable \(h\), choose simple functions \(h_n\) converging uniformly to \(h\). Then \((Jf)h_n\to(Jf)h\) in \(X^*\) and \(fh_n\to fh\) in \(X\). Hence \(P_ZS((Jf)h_n)\) and \(T_Z(fh_n)\) converge in \(L_1(\mu)\) to \(P_ZS((Jf)h)\) and \(T_Z(fh)\), respectively. Passing to a common subsequence with almost everywhere convergence gives \eqref{eq:mult}, since \(\lambda_f\) is finite almost everywhere.

\lead{Two substitutions in \eqref{eq:mult}.}By \eqref{eq:wf}, \(w_f=r_f(1-w_f)\), so
\[
       (J\one)w_f=(J\one)r_f(1-w_f)=\frac{(Jf)(1-w_f)}{f}.
\]
For bounded \(h\), apply \eqref{eq:mult} first with \(\one\) in place of \(f\) and \(w_fh\) in place of \(h\), and then with \(f\) unchanged and \((1-w_f)h/f\) in place of \(h\). Both \(w_fh\) and \((1-w_f)h/f\) are bounded since \(0<w_f<1\) and \(f\) is bounded away from zero. We obtain
\[
\begin{aligned}
 \lambda_{\one} T_Z(w_fh)&=P_ZS\bigl((J\one)w_fh\bigr)\\
 &=P_ZS\bigl((Jf)(1-w_f)h/f\bigr)=\lambda_f T_Z((1-w_f)h).
\end{aligned}
\]
Since \(T_Z((1-w_f)h)=T_Zh-T_Z(w_fh)\), we have
\[
      (\lambda_{\one}+\lambda_f)T_Z(w_fh)=\lambda_f T_Zh .
\]
Dividing on \(Z\), where \(\lambda_{\one}+\lambda_f>0\) almost everywhere, gives

\begin{equation}\label{eq:bounded}
   T_Z M_{w_f}=M_{s_f}T_Z,\qquad
   s_f=\frac{\lambda_f}{\lambda_{\one}+\lambda_f}\ \text{on }Z,
   \qquad s_f=0\ \text{off }Z.
\end{equation}
Both multipliers in \eqref{eq:bounded} are bounded by one, so the identity extends to all of \(X\) by density. We have used neither \(\lambda_f=\lambda_{\one}\) nor a bound for \(1/\lambda_{\one}\).

\lead{From multipliers to sets.}By induction and linearity \eqref{eq:bounded} gives \(T_Z M_{q(w_f)}=M_{q(s_f)}T_Z\) for every polynomial \(q\). Uniform approximation gives the same identity for continuous functions on \([0,1]\). For \(a\in\R\) use
\[
            \varphi_n(s)=\min\{1,n\max(s-a,0)\}.
\]
Then \(\varphi_n\uparrow\one_{(a,\infty)}\) on \([0,1]\), including at \(a\). By order continuity, for \(b=w_f\) and \(b=s_f\) we have \(\varphi_n(b)x\to\one_{\{b>a\}}x\) in \(X\) for every \(x\in X\). Since \(P_ZT_Z=T_Z\), it follows that
\[
           T_Z P_{\{w_f>a\}}=P_{Z\cap\{s_f>a\}}T_Z .
\]

Let \(\mathcal C\) consist of the measurable sets \(A\) for which \(T_Z P_A=P_D T_Z\) for some measurable set \(D\). It contains \(\varnothing,\Om\). If \(A,A'\) have corresponding sets \(D,D'\), then subtraction from \(T_Z\) and multiplication of projections give
\[
 T_Z P_{A^c}=P_{D^c}T_Z,\qquad T_Z P_{A\cap A'}=P_{D\cap D'}T_Z .
\]
Thus \(A\cup A'\in\mathcal C\), with corresponding set \(D\cup D'\). Order continuity gives strong convergence for increasing sequences of these projections. It follows by taking finite partial unions that \(\mathcal C\) is a \(\sigma\)-algebra modulo null sets. Since it contains \(\{w_f>a\}\) for every positive simple function \(f\) bounded away from zero and every \(a\in\R\), it contains \(\mathcal A\) of Lemma~\ref{lem:generating}. Here we use \(\gr(X)=\{0\}\). The second assertion of that lemma gives \(\mathcal A=\Sigma\), hence \(\mathcal C=\Sigma\) modulo null sets.

\lead{Conclusion.}For disjointly supported \(x,y\) take \(A=\operatorname{supp}x\). Choose \(D\) with \(T_Z P_A=P_D T_Z\). Since \(x=P_Ax\) and \(y=P_{A^c}y\), we have \(T_Z x=P_D T_Z x\) and \(T_Z y=P_{D^c}T_Z y\), so \(T_Z\) preserves disjointness. For each finite partition \(\pi\), the vectors \(T_Z\one_D\), \(D\in\pi\), are therefore pairwise disjoint, so
\[
            \one_Z\sum_{D\in\pi}|T\one_D|
            =\sum_{D\in\pi}|T_Z \one_D|=|T_Z \one|.
\]
Taking the essential supremum over \(\pi\) gives \(v_T=|T_Z \one|<\infty\) almost everywhere on \(Z\), whence \(\mu(Z)=0\).

Apply this result to \(T^{-1}\) as well. To apply it on \(X^*\), note that \(X^*\) is smooth and strictly convex. Indeed, by reflexivity a nonzero element of \(X^*\) attains its norm on \(X\), and strict convexity makes the norming unit vector unique. Conversely, if two unit functionals have a midpoint of norm one, a unit vector norming the midpoint norms them both, so smoothness of \(X\) gives equality. Finally \(B\in\gr(X^*)\) implies \(B^*\in\gr(X^{**})=\gr(X)\) under the canonical identification, so \(B=0\). Thus the first part of the proof applies to \(T^*\) and \(S\) on \(X^*\). This completes the proof of Proposition~\ref{prop:variation}.
\end{proof}

\endgroup
\begingroup
\setlength{\abovedisplayskip}{5pt plus 1pt minus 2pt}
\setlength{\belowdisplayskip}{5pt plus 1pt minus 2pt}
\setlength{\parskip}{1.5pt plus 1pt minus 1pt}
\room{11}\begin{corollary}[Variation along the cylinder partitions]\label{variation}
Let \(X\) be a reflexive, smooth, strictly convex real Banach lattice with \(\gr(X)=\{0\}\), represented as in Lemma~\ref{rep} on \(\{0,1\}^{\N}\) with a completed Borel probability measure \(\mu\). Let \(\DD_n\) be the partition determined by the first \(n\) coordinates. Then for every \(T\in\iso(X)\) and \(L\in\{T,T^{-1},T^*,(T^{-1})^*\}\), \(v_L\) is finite almost everywhere and
\begin{equation}\label{eq:cylvar}
                 v_L=\lim_n\sum_{D\in\DD_n}|L\one_D|\quad\text{almost everywhere}.
\end{equation}
\end{corollary}
\begin{proof}
Finiteness follows from Proposition~\ref{prop:variation}.

The sums in \eqref{eq:cylvar} increase and are bounded by \(v_L\). For any finite partition of \(\Om\) the corresponding sum is the pointwise maximum of \(|L\epsilon|\) over all signs constant on its cells. Approximate each such \(\epsilon\) in measure by signs \(\epsilon_j\) depending on finitely many coordinates. Passing to a subsequence, we may assume that \(\epsilon_j\to\epsilon\) almost everywhere. By order continuity, \(\epsilon_j\to\epsilon\) in the norm of \(X\) or \(X^*\), as appropriate. Hence \(L\epsilon_j\to L\epsilon\) in \(L_1(\mu)\) and, along a subsequence, almost everywhere. Each \(|L\epsilon_j|\) is bounded by the right hand side of \eqref{eq:cylvar}. This proves the reverse inequality by taking the essential supremum over the finite partitions.
\end{proof}

\lead{Signed kernels.}In the setting of Corollary~\ref{variation}, fix \(T\) and put \(S=(T^{-1})^*\). For each of the four operators \(L\) there are finite signed Borel measures \(\nu_t^L\) such that, for each bounded Borel function \(f\),
\[
 (Lf)(t)=\int f\,d\nu_t^L,\qquad |\nu_t^L|(\Om)=v_L(t)\quad\text{a.e.}
\]
For this representation on bounded functions see Sourour \cite[Theorem~6.1 and the subsequent remark]{Sourour}, Kalton \cite[Theorem~3.1]{K84}, and \cite[\S1.6, Theorem~1.31]{PR}. For positive operators see \cite[\S3]{K93}.

Choose versions of \(L\one_D\) on the countably many cylinders so that all subdivision identities hold off one null set. By \eqref{eq:cylvar}, for almost every \(t\) the supremum of \(|(Lf)(t)|\) over cylinder functions with \(|f|\le\one\) is \(v_L(t)<\infty\). Extend the functional \(f\mapsto(Lf)(t)\) to \(C(\Om)\) and apply the Riesz representation theorem. Order continuity and bounded convergence for \(\nu_t^L\) give the formula for bounded Borel functions by the monotone class theorem. The null set may depend on \(f\). For a fixed Borel null set \(H\), testing on \(H\cap D\) for all cylinders \(D\) gives \(|\nu_t^L|(H)=0\) for almost every \(t\).

\lead{Kalton's three kernels.}In \cite[Lemma~6.4 and proof of Proposition~6.8]{JMST} the squares of the images of the Haar functions are summed over each dyadic level and convex combinations are taken. Kalton \cite[\S4, Lemmas~4.1--4.3]{K93} treats \(A\) and \(B^*\) together, using a selection lemma which he traces to \cite{JMST}. Here finite variation makes it possible to compute the limits without averaging.

For \(D\in\DD_n\) let \(h_D\) be the difference of the indicators of its two successors. Only \(|h_D|=\one_D\) matters. For a cylinder \(E\) and \(L,M\in\{T,S\}\) we have almost everywhere
\[
 \lim_{n\to\infty}\sum_{\substack{D\in\DD_n\\D\subseteq E}}
   |Lh_D(t)|\,|Mh_D(t)|
 =\sum_{s\in E}|\nu_t^L(\{s\})|\,|\nu_t^M(\{s\})|.
\]
Indeed, put \(\alpha=|\nu_t^L|\) and \(\beta=|\nu_t^M|\). The sum is bounded by \(\sum_D\alpha(D)\beta(D)\) over the same cells. As they refine \(E\), this bound decreases to the \((\alpha\times\beta)\)-measure of the diagonal in \(E\times E\), which is the right hand side. Conversely, any finite set of common atoms in \(E\) is eventually separated by the cylinders. For the cell \(D\) containing such an atom \(s\), \(|Lh_D(t)|\) tends to \(\alpha(\{s\})\), since the error is at most \(\alpha(D\setminus\{s\})\), and similarly for \(M\). This proves the reverse inequality.

For \((L,M)=(T,S),(T,T),(S,S)\) the sums on the left are \(P_n\one_E,Q_n\one_E,R_n\one_E\) in the notation of \cite[\S4]{K93}. Write \(P,Q,R\) for the positive operators given by the respective atomic kernels on the right. These sums detect only the atoms. For their measurable enumeration see Kalton \cite[Theorem~2.10]{K78} and \cite[Theorem~4.1]{K84}. Under the hypotheses of Proposition~\ref{rows}, each \(\nu_t^L\) is supported on at most \(\lfloor36/\delta^2\rfloor\) points for almost every \(t\), where \(\delta=\is(X)>0\).

\endgroup
\newsec{Two reflections and a local spectral estimate}{spectral}

The estimate below compares two products of reflections on \(X\). Only the range \(X_D\) of the first band projection needs a function space representation, since it is on this band that we use the \(L_2\) estimate. The separation constant is that of \(X\). This distinction will be important in \S\ref{generalcase}, where \(X\) need not have a weak unit.

\begin{proposition}\label{local}
Let \(X\) be a nonzero real Banach lattice with order-continuous norm. Suppose that \(\delta=\is(X)>0\) and put \(\eta=\delta^2/36\). Let \(T\in\iso(X)\), and let \(P_D,P_E\) be band projections on \(X\). Put \(P=P_D\), \(Q=TP_ET^{-1}\), and \(X_D=PX\).

Suppose that \(X_D\) is represented lattice isometrically on a finite measure space \((D,\Sigma_D,\mu)\) with continuous inclusions \(L_\infty(D,\mu)\subseteq X_D\subseteq L_1(D,\mu)\). Assume further that \(A=PQP|_{X_D}:X_D\to X_D\) agrees on \(L_\infty(D,\mu)\) with an operator \(A_2:L_2(D,\mu)\to L_2(D,\mu)\) satisfying \(\n{A_2}_{2\to2}\le\eta\). Then
\begin{equation}\label{eq:zero}
 PQ=QP=0,\qquad \text{and}\qquad P_D T P_E=P_E T^{-1}P_D=0 .
\end{equation}
\end{proposition}
\begin{proof}
If \(x\in X_D\cap L_2(D,\mu)\), then \(x\one_{\{|x|\le j\}}\to x\) in both norms by order continuity. Since convergence in either norm implies convergence in measure, \(Ax=A_2x\). Thus both operators map the intersection into itself and all their powers agree there. We have \(\n A_{X_D\to X_D}\le1\) by contractivity of \(P,Q\). The small bound \(\eta\) is assumed only for \(\n{A_2}_{2\to2}\).

The projections \(P,Q\) are contractive and \(V=2P-I_X\), \(W=2Q-I_X=T(2P_E-I_X)T^{-1}\) are rotations. We choose these signs so that \(V\) fixes \(X_D=PX\) pointwise and \(W\) fixes \(QX\) pointwise.

Put \(U=VW\). Since \(VUV=U^{-1}\), the operator \((U+U^{-1})/2\) commutes with \(V\) and hence with \(P\). Also \(PV=VP=P\), so \(PU^{-k}P=PVU^kVP=PU^kP\) for every integer \(k\). Thus
\[
 B:=\left.\frac{U+U^{-1}}{2}\right|_{X_D}
   =PU|_{X_D}=PW|_{X_D}=2A-I_{X_D}.
\]
Here \(I_{X_D}\) is the identity on \(X_D\). The Chebyshev recurrence for \((U^k+U^{-k})/2\) now gives
\begin{equation}\label{eq:cheb}
 P U^k|_{X_D}=\mathsf T_{|k|}(B),\qquad k\in\mathbb Z,
\end{equation}
where \(\mathsf T_n(\cos\theta)=\cos(n\theta)\). Since \(U\in\iso(X)\) and \(P\) is contractive on \(X\), \(\n{\mathsf T_{|k|}(B)}_{X_D\to X_D}\le1\).

For \(0<d\le1/9\) we claim that
\begin{equation}\label{eq:bound}
 \n{A_2}_{2\to2}\le d
 \quad\Longrightarrow\quad
 \n{VW-WV}_{X\to X}\le 6\sqrt{d(1-d)} .
\end{equation}
Assume that \(\n{A_2}_{2\to2}\le d\). Since \(VW-WV=U-U^{-1}\), it will suffice to estimate the operator corresponding to the function \(e^{i\theta}-e^{-i\theta}=2i\sin\theta\).

For bounded \(x,y\) supported on \(D\), let \(c_k=\int y\,PU^kx\,d\mu\), \(k\in\mathbb Z\). Since \(Px=x\) and \(PU^{-k}P=PU^kP\), we have \(c_{-k}=c_k\). By \eqref{eq:cheb}, \(|c_k|\le\n{x}_X\n{y}_{X^*}\), where \(y\) acts on \(X\) by \(h\mapsto\int_D y\,Ph\,d\mu\). Thus \(F(z)=c_0+2\sum_{k\ge1}c_k z^k\) is analytic for \(|z|<1\). Near zero the Chebyshev recurrence gives
\begin{equation}\label{eq:res}
 F(z)=\int y(1-z^2)\big((1+z)^2 I_{L_2(D)}-4z A_2\big)^{-1} x\,d\mu.
\end{equation}
Indeed, multiplying \(I_{X_D}+2\sum_{k\ge1}\mathsf T_k(B)z^k\) by
\((1+z^2)I_{X_D}-2zB=(1+z)^2I_{X_D}-4zA\) gives \((1-z^2)I_{X_D}\) by the recurrence. Since the powers of \(A\) and \(A_2\) agree on bounded \(x\), the two series give the same scalar coefficients after pairing with \(y\). In \eqref{eq:res} we use the complexification of \(L_2(D,\mu)\) and the bilinear pairing.

\room{13}\lead{Localization on an arc.}Put \(q(\theta)=\cos^2(\theta/2)\) and \(a=2\arcsin\sqrt d\). On \([0,2\pi]\) the set \(\{q\le d\}\) is the arc \([\pi-a,\pi+a]\). We use normalized Lebesgue measure \(dm(\theta)=d\theta/(2\pi)\) on the circle and write \(\widehat\psi(k)=\int\psi(\theta)e^{-ik\theta}\,dm(\theta)\).

Suppose \(q(\theta)>d\). For \(z=re^{i\theta}\), \(0\le r\le1\), we have
\[
 |1+z|^2=(1-r)^2+4r q(\theta)>4rd\ge 4|z|\,\n{A_2}_{2\to2}.
\]
The Neumann series applies since Hilbert space complexification preserves \(\n{A_2}_{2\to2}\). Thus the right hand side of \eqref{eq:res} is analytic along this radius, including its endpoint, and agrees with \(F\) for \(r<1\) by analytic continuation. At \(z=e^{i\theta}\), replacing \(z\) by \(z^{-1}\) multiplies the numerator by \(-z^{-2}\) and the operator inside the inverse by \(z^{-2}\). The two boundary values therefore cancel. Since \(c_{-k}=c_k\),
\[
 \sum_{k\in\mathbb Z}r^{|k|}c_k e^{ik\theta}
   =\tfrac12\big(F(re^{i\theta})+F(re^{-i\theta})\big)\longrightarrow0
   \quad(r\uparrow1).
\]
The convergence is uniform on compact subsets of \(\{q>d\}\), since there the strict inequality above has a uniform positive margin for \(0\le r\le1\).

Let \(\psi\) be a continuous \(2\pi\)-periodic function with absolutely summable Fourier coefficients, vanishing on a neighborhood of \(\{q\le d\}\). Integrating against \(\psi\,dm\), we obtain
\[
 0=\lim_{r\uparrow1}\sum_k r^{|k|}c_k\widehat\psi(-k)
  =\sum_k c_k\widehat\psi(-k)=\sum_k c_k\widehat\psi(k).
\]
Here the series for \(r<1\) converges uniformly, the passage to the limit uses \(\sup_k|c_k|<\infty\) and \(\sum_k|\widehat\psi(k)|<\infty\), and the last equality follows from \(c_{-k}=c_k\).

Write \(\psi(U)=\sum_k\widehat\psi(k)U^k\). For this calculation we complexify \(X\) with the norm \(\n{x+iy}=\sup_t\n{x\cos t-y\sin t}_X\), so that real operators retain their norms. The series converges absolutely in operator norm, and multiplication of functions corresponds to multiplication of operators. The last display gives
\[
              \int y\,P\psi(U)Px\,d\mu=0
\]
for all bounded \(x,y\) supported on \(D\). Since bounded functions separate the elements of \(L_1(D,\mu)\) and are dense in \(X_D\) by order continuity, \(P\psi(U)P=0\).

We need a consequence of this identity for \emph{odd} functions. First, choose a smooth even periodic function \(g\) vanishing near \(\{q\le d\}\) and equal to one on the support of \(\psi\). This is possible since the arc is invariant under \(\theta\mapsto-\theta\) modulo \(2\pi\). Two integrations by parts give \(\widehat g(k)=O(k^{-2})\), so \(Pg(U)P=0\). Since \(Vg(U)V=g(U^{-1})=g(U)\), the operator \(g(U)\) commutes with \(P=(I_X+V)/2\). Thus
\[
 Pg(U)=g(U)P=Pg(U)P=0.
\]
From \(\psi=g\psi=\psi g\) it follows that \(P\psi(U)=\psi(U)P=0\). If \(\psi\) is odd, then
\[
           \psi(U)=V\psi(U)V=\psi(U^{-1})=-\psi(U).
\]
The first equality follows from \(V=2P-I_X\). Consequently \(\psi(U)=0\) on all of \(X\).

\room{18}\lead{An estimate for the commutator.}We may therefore replace \(\sin\theta\) by any odd periodic function with absolutely summable Fourier coefficients that agrees with \(\sin\theta\) on a neighborhood of the arc. We choose one whose coefficients can be summed explicitly.

Take the largest integer \(n\) with \(na<\pi/2\) and put \(\beta=\pi/(2n)\). Since \(d\le1/9\), we have \(a<\pi/4\), so \(n\ge2\) and
\[
                \frac{\pi}{2(n+1)}\le a<\beta.
\]
Let \(s(t)=\sin t\) for \(|t|\le\beta\) and extend \(s\) to \(\R\) by \(s(t+2\beta)=-s(t)\). The resulting function is continuous and odd, with period \(4\beta=2\pi/n\). Only multiples of \(n\) occur in its Fourier series, and translation by \(2\beta\) rules out the even multiples. Thus
\[
 s(t)=\sum_{j\ge0} b_j\sin(m_j t),\qquad m_j=(2j+1)n,
\]
where
\[
 b_j=\frac{2}{\beta}\int_0^\beta\sin t\sin(m_jt)\,dt
     =\frac{2(-1)^j\cos\beta}{\beta(m_j^2-1)} .
\]
Indeed, write \(2\sin t\sin(m_jt)=\cos((m_j-1)t)-\cos((m_j+1)t)\) and use \(m_j\beta=(2j+1)\pi/2\). The series converges absolutely. Since \(\sin(m_j\beta)=(-1)^j\), evaluating at \(\beta\) gives
\[
                   \sum_{j\ge0}|b_j|=s(\beta)=\sin\beta .
\]

For \(|\theta-\pi|\le\beta\) we have \(s(\theta-\pi)=-\sin\theta\). The function \(\psi(\theta)=\sin\theta+s(\theta-\pi)\) is odd and vanishes on a neighborhood of the arc, since \(a<\beta\). Thus \(\psi(U)=0\). Using \(\sin(m_j(\theta-\pi))=(-1)^{m_j}\sin(m_j\theta)\), we get
\[
 U-U^{-1}=-\sum_{j\ge0}(-1)^{m_j}b_j(U^{m_j}-U^{-m_j}).
\]
Since every power of \(U\) belongs to \(\iso(X)\), it follows that
\[
 \n{VW-WV}_{X\to X}\le 2\sum_{j\ge0}|b_j|
     =2\sin\beta\le3\sin a=6\sqrt{d(1-d)} .
\]
The last inequality follows from \(\sin\beta/\sin a\le\beta/a\le(n+1)/n\le3/2\) by concavity of the sine on \([0,\pi/2]\). This proves \eqref{eq:bound}.

\lead{Use of separation.}Since \(0<\delta\le2\), we may take \(d=\eta=\delta^2/36\) in \eqref{eq:bound}. Then
\[
                \n{VW-WV}_{X\to X}\le 6\sqrt{\eta(1-\eta)}=\delta\sqrt{1-\eta}<\delta.
\]
Both \(VW\) and \(WV\) belong to \(\iso(X)\), so \(VW=WV\) by the definition of \(\delta\). Thus \(4(PQ-QP)=VW-WV=0\), and \(A^2=A\). For every bounded \(x\) supported on \(D\), agreement of powers yields \(A_2^2x=A_2x\). As \(\n{A_2}_{2\to2}\le\eta<1\), this implies \(Ax=A_2x=0\). By density, \(A=0\) on \(X_D\), and hence \(PQ=QP=PQP=0\). Multiplying \(PQ=0\) on the right by \(T\) and \(QP=0\) on the left by \(T^{-1}\) gives \eqref{eq:zero}.
\end{proof}

The representation in \cite[Theorem~6.3(b)]{K93} allows countably many terms. Here \eqref{eq:zero} forces \(P_DTP_E\) to vanish whenever the compression in Proposition~\ref{local} is sufficiently small. On each of the graphs obtained below this will give a lower bound of \(\delta^2/36\) for the product of the corresponding coefficients of \(T\) and \(T^{-1}\) (Lemma~\ref{graph}).

\newsec{\sumstitle}{kernels}
\setlength{\parskip}{2.5pt plus 1pt minus 1pt}
\setlength{\abovedisplayskip}{7pt plus 1pt minus 2pt}
\setlength{\belowdisplayskip}{7pt plus 1pt minus 2pt}

In this section we first obtain simultaneous formulas for \(T\) and \(T^{-1}\) in the Cantor set representation of Lemma~\ref{binary} (Proposition~\ref{rows}). We prove that for each \(f\in X\) and almost every \(t\), \((Tf)(t)\) is a linear combination of at most \(N\) values \(f(s)\), with \(N\) independent of \(T\). This will give Theorem~\ref{weightedform} and, in Section~\ref{weight}, Lemma~\ref{matrices}. We prove Theorem~\ref{finiteDPO} in full generality in \S\ref{generalcase}.

For the representation of order-continuous operators with purely atomic kernels as countable sums of weighted composition operators see Weis \cite[Theorem~6.2, (i)$\Rightarrow$(ii)]{Weis}, who attributes this result to Kalton. For related representations in the rearrangement-invariant setting see \cite[Proposition~6.3 and Theorem~6.4]{KR}.

Suppose that \(X\) is a uniformly convex and uniformly smooth real Banach lattice represented as in Lemma~\ref{rep}, and that \(\delta=\is(X)>0\). Then \(X\) is reflexive, smooth, and strictly convex, and \(\gr(X)=\{0\}\) by \S\ref{separationconstant}. Thus we may apply Propositions~\ref{prop:variation} and~\ref{local}, the latter with \(\eta=\delta^2/36\).

\subsection{Estimates on rectangles}
Fix \(T\in\iso(X)\) and put \(S=(T^{-1})^*\). On a rectangle \(D\times E\) we consider \((Tf)(t)\) for \(t\in D\) and \(f\) supported in \(E\). Thus the corresponding operator is \(P_DTP_E\). Partition the first copy of \(\Om\) according to the integer part of \(\max(v_T,v_S)\) and the second according to that of \(\max(v_{T^*},v_{T^{-1}})\). By Proposition~\ref{prop:variation} this gives countably many rectangles \(D_0\times E_0\) up to null sets. On each, choose \(m\ge1\) bounding both maxima on their respective sides.

Let \(L\) be a bounded operator on \(X\) or \(X^*\). For any finite partition of \(E\), the sum in \eqref{eq:variation} is the pointwise maximum of \(|Lh|\) over signs on its cells, extended by zero off \(E\). Hence \(v_L(E)\) is the essential supremum of \(|Lh|\) for simple \(h\) with \(|h|\le\one_E\). For finitely many disjoint \(E_j\), combining their partitions gives \(\sum_j v_L(E_j)\le v_L\).

\begin{lemma}[Local Hilbert estimates]\label{schur}
Let \(X\) be a reflexive real Banach lattice represented on \((\Om,\Sigma,\mu)\) as in Lemma~\ref{rep}. Let \(L\) be a bounded operator on \(X\) or \(X^*\). If \(D,E\) are measurable, \(v_L(E)\le b\) on \(D\), and \(v_{L^*}(D)\le m\) on \(E\), then \(P_DLP_E\) on simple functions extends to \(L_2(\mu)\) with
\begin{equation}\label{eq:rect}
 \n{P_D L P_E}_{2\to2}^2\le mb .
\end{equation}
\end{lemma}
\begin{proof}
Write \(P_Eh=\sum_j a_j\one_{E_j}\) for a simple \(h\), where the \(E_j\) partition \(E\). By Cauchy--Schwarz, on \(D\) we have
\[
 |LP_Eh|^2\le\Big(\sum_j |L\one_{E_j}|\Big)\Big(\sum_j |a_j|^2|L\one_{E_j}|\Big)
 \le b\sum_j |a_j|^2|L\one_{E_j}|.
\]
For \(\epsilon_j=\one_D\sgn(L\one_{E_j})\), the adjoint bound gives
\[
 \int_D |L\one_{E_j}|\,d\mu=\int_{E_j}L^*\epsilon_j\,d\mu
 \le\int_{E_j}v_{L^*}(D)\,d\mu\le m\mu(E_j).
\]
Thus \(\n{P_DLP_Eh}_2^2\le bm\sum_j|a_j|^2\mu(E_j)\le bm\n h_2^2\). Density gives \eqref{eq:rect}.
\end{proof}

On \(D_0\times E_0\) all four restrictions have \(L_2\) operator norm at most \(m\). Testing on simple functions shows that the Hilbert space adjoints of the extensions of \(P_{D_0}TP_{E_0}\) and \(P_{D_0}SP_{E_0}\) are the extensions of \(P_{E_0}T^*P_{D_0}\) and \(P_{E_0}T^{-1}P_{D_0}\), respectively.

\begin{lemma}[Vanishing of small restrictions]\label{vanish}
Let \(X\) be a uniformly convex and uniformly smooth real Banach lattice represented on \((\Om,\Sigma,\mu)\) as in Lemma~\ref{rep}. Suppose that \(\delta=\is(X)>0\). Let \(T\in\iso(X)\), \(S=(T^{-1})^*\), and let \(D,E\) be measurable. Suppose \(v_T,v_S\le m\) on \(D\) and \(v_{T^*},v_{T^{-1}}\le m\) on \(E\), where \(m\ge1\). Put \(\eta=\delta^2/36\) and \(b=\eta/m\). If \(v_T(E)+v_S(E)\le b\) almost everywhere on \(D\), then \(P_DTP_E=P_ET^{-1}P_D=0\). The same conclusion holds if \(v_{T^*}(D)+v_{T^{-1}}(D)\le b\) on \(E\).
\end{lemma}
\begin{proof}
Let \(R_2\) and \(U_2\) be the \(L_2\) extensions of \(P_DTP_E\) and \(P_ET^{-1}P_D\), respectively. If \(v_T(E)+v_S(E)\le b\) on \(D\), apply \eqref{eq:rect} to \(P_DTP_E\) and \(P_DSP_E\). Since the latter extends to \(U_2^*\), we get
\[
 \n{R_2}_{2\to2},\ \n{U_2}_{2\to2}\le\sqrt{mb},\qquad
 \n{R_2U_2}_{2\to2}\le mb=\eta .
\]
Under the second hypothesis apply \eqref{eq:rect} to \(P_ET^*P_D\) and \(P_ET^{-1}P_D\), obtaining the same bounds.

By truncation and uniqueness of limits in measure the extensions agree with the restrictions on \(X\cap L_2(\mu)\). Thus for bounded \(h\) supported on \(D\), \(U_2h=P_ET^{-1}h\) belongs to this intersection and \(R_2U_2h=P_DTP_ET^{-1}h\). Proposition~\ref{local} now gives \eqref{eq:zero}.
\end{proof}

\room{11}\subsection{Splitting the rectangles}
\begingroup
\setlength{\parskip}{1.5pt plus 1pt minus 1pt}
\setlength{\abovedisplayskip}{5pt plus 1pt minus 2pt}
\setlength{\belowdisplayskip}{5pt plus 1pt minus 2pt}

For \(E,D\in\Sigma\) put, modulo null sets,
\[
 \tau(E)=\{v_T(E)>0\},\qquad \sigma(D)=\{v_{T^{-1}}(D)>0\}.
\]
By the definition of \(v_T(E)\) and density of simple functions in \(X_E\), \(\tau(E)\) is the essential union of the supports of \(Tx\), \(x\in X_E\). The same holds for the other three variations.

Recall that \(S=(T^{-1})^*\). By reflexivity \(J\) is onto, and by Lemma~\ref{normalized} it preserves supports. Thus \(J(X_E)=(X^*)_E\). Using \(J(Tx)=S(Jx)\) and then taking adjoints gives
\[
 P_DTP_E=0\quad\Longleftrightarrow\quad P_DSP_E=0
          \quad\Longleftrightarrow\quad P_ET^{-1}P_D=0 .
\]
Varying \(D\) gives \(\tau(E)=\{v_S(E)>0\}\). Likewise \(\sigma(D)=\{v_{T^*}(D)>0\}\) by applying the argument to \(T^{-1}\). These equalities concern supports. We retain both variations in the estimate of Lemma~\ref{vanish}.

\begin{proposition}[Simultaneous decomposition]\label{split}
Let \(X\) be a uniformly convex and uniformly smooth real Banach lattice represented on \((\Om,\Sigma,\mu)\) as in Lemma~\ref{rep}. Suppose that \(\delta=\is(X)>0\). For \(T\in\iso(X)\) put \(S=(T^{-1})^*\). Then, after removing null sets from the two axes, \(\Om\times\Om\) has a countable partition into rectangles obtained by successively partitioning one side at a time. On each rectangle \(A\times B\) either \(P_ATP_B=P_ASP_B=0\) or the maps \(E\mapsto\tau(E)\cap A\) and \(D\mapsto\sigma(D)\cap B\) are inverse Boolean isomorphisms between the measure algebras of \(B\) and \(A\). We call the latter rectangles \emph{active}.
\end{proposition}
\begin{proof}
The maps \(\tau\) and \(\sigma\) preserve countable unions. Indeed, after making the sets disjoint, split each bounded function supported on their union into its restrictions to the individual sets and use order continuity in \(X\) and \(X^*\). By the equivalences just proved,
\[
 \tau(E)\cap D=\varnothing\quad\Longleftrightarrow\quad\sigma(D)\cap E=\varnothing.
\]

Fix \(D_0\times E_0\) as above and put \(b=\delta^2/(36m)\). For \(E\subseteq E_0\) take \(D=D_0\cap\{v_T(E)+v_S(E)\le b\}\). By Lemma~\ref{vanish}, \(P_DTP_E=0\) and \(P_DSP_E=(P_ET^{-1}P_D)^*=0\). Hence \(v_T(E)+v_S(E)>b\) almost everywhere on \(\tau(E)\cap D_0\). For disjoint \(E_1,\ldots,E_k\subseteq E_0\), almost everywhere on \(D_0\cap\bigcap_{j=1}^k\tau(E_j)\) we have
\[
       kb<\sum_{j=1}^k\big(v_T(E_j)+v_S(E_j)\big)
         \le v_T+v_S\le2m.
\]
Thus a positive intersection requires \(k\le 2m/b\). The same bound holds for \(E_0\cap\bigcap_{j=1}^k\sigma(D_j)\) with disjoint \(D_j\subseteq D_0\), by the second part of Lemma~\ref{vanish}.

In a measurable \(F\subseteq D_0\) of positive measure choose the largest \(k\) for which disjoint \(E_1,\ldots,E_k\subseteq E_0\) give a set \(A=F\cap\bigcap_{j=1}^k\tau(E_j)\) of positive measure. For \(k=0\) set \(A=F\). In this case both restrictions to \(F\times E_0\) vanish. Otherwise \(\tau(E_0\setminus\bigcup_j E_j)\cap A=\varnothing\) by maximality. Moreover, if disjoint subsets of some \(E_j\) had images meeting in a positive part of \(A\), replacing \(E_j\) by these two subsets would give \(k+1\) sets. Thus \(E\mapsto\tau(E)\cap A\) preserves disjointness on subsets of each \(E_j\).

A maximal disjoint family of such sets \(A\), including those for \(k=0\), is countable by finiteness of \(\mu\) and covers \(D_0\) modulo null sets, since the construction applies to any positive remainder. For each \(A\) use the corresponding partition of \(E_0\). Repeat the construction in reverse on each rectangle. Further restrictions preserve disjointness. On each resulting \(A\times B\) split off \(A\setminus\tau(B)\) and \(B\setminus\sigma(A)\) as zero strips. Removing either strip leaves the support on the opposite side unchanged by the equivalence at the beginning of the proof.

Choose representatives of the cells in these countably many partitions. On each axis discard the null sets where cells overlap or fail to cover their parent set. The rectangles, including the zero strips, now partition the product of the two remaining sets.

On each remaining \(A\times B\) the two maps preserve disjointness, unions, and the full set, hence relative complements. For \(E\subseteq B\) and \(D\subseteq A\), applying the initial equivalence to \(A\setminus D\) gives
\[
 \tau(E)\cap A\subseteq D\quad\Longleftrightarrow\quad
 \sigma(A\setminus D)\cap E=\varnothing\quad\Longleftrightarrow\quad E\subseteq\sigma(D)\cap B.
\]
Passing to relative complements reverses both inclusions. Thus \(\tau(E)\cap A=D\) if and only if \(\sigma(D)\cap B=E\).
\end{proof}

On each active rectangle \(A\times B\) we shall describe the values of \(Th\) on \(A\) for functions \(h\) supported in \(B\) and, at the same time, the values of \(T^{-1}k\) on \(B\) for functions \(k\) supported in \(A\).

\begin{lemma}[Weighted composition on an active rectangle]\label{graph}
Let \(X\) be a uniformly convex and uniformly smooth real Banach lattice represented as in Lemma~\ref{rep} on \(\Om=\{0,1\}^{\N}\) with a completed Borel probability measure \(\mu\). Suppose that \(\delta=\is(X)>0\). Put \(\eta=\delta^2/36\) and fix \(T\in\iso(X)\). Let \(A\times B\) be an active rectangle of Proposition~\ref{split}. Then there exist a bimeasurable bijection \(\phi:A\to B\) modulo null sets and measurable weight functions \(a\) on \(A\) and \(b\) on \(B\), both finite almost everywhere, such that for all \(h,k\in X\) we have
\begin{equation}\label{eq:joint}
 \begin{split}
     (P_A T P_B h)(t)&=a(t)h(\phi(t)),\\
     (P_B T^{-1}P_A k)(s)&=b(s)k(\phi^{-1}(s)),
 \end{split}
\end{equation}
where the identities hold almost everywhere on \(A\) and \(B\), respectively. The exceptional null set may depend on \(h\) in the first identity and on \(k\) in the second. Both \(\phi\) and \(\phi^{-1}\) map null sets to null sets. Moreover,
\begin{equation}\label{eq:entries}
 \eta\le a(t)b(\phi(t))\le1\quad\text{almost everywhere}.
\end{equation}
\end{lemma}
\begin{proof}
We may assume that \(A\) and \(B\) are Borel sets. We write each \(s\in\Om=\{0,1\}^{\N}\) as \(s=(s_1,s_2,\ldots)\), where \(s_j\) denotes the \(j\)-th coordinate of \(s\). For \(j\in\N\) let \(C_j=\{s\in\Om:s_j=1\}\). Using Borel representatives, define \(\phi:A\to\Om\) by \((\phi(t))_j=\one_{\tau(C_j\cap B)\cap A}(t)\). By construction, the identity
\[
                 \phi^{-1}(E)=\tau(E\cap B)\cap A
\]
holds modulo null sets for \(E=C_j\), \(j\in\N\). The family of Borel sets \(E\) for which this identity holds is a \(\sigma\)-algebra. Indeed, taking preimages under \(\phi\) preserves countable unions and takes complements in \(\Om\) to relative complements in \(A\). By Proposition~\ref{split}, the map \(E\mapsto\tau(E\cap B)\cap A\) has the same properties. Since the sets \(C_j\) generate the Borel \(\sigma\)-algebra of \(\Om\), the identity holds for every Borel set \(E\subseteq\Om\).

Taking \(E=B\) gives \(\phi^{-1}(B)=\tau(B)\cap A=A\) modulo null sets. Taking \(E\) to be a Borel null set shows that \(\phi\) is nonsingular, so the identity extends to all \(E\in\Sigma\). The same construction for \(D\mapsto\sigma(D)\cap B\) gives an inverse almost everywhere, since both compositions preserve every coordinate. Restricting to conull Borel subsets gives the required bijection.

Set \(a=P_AT\one_B\) on \(A\) and \(b=P_BT^{-1}\one_A\) on \(B\). For \(E\subseteq B\), the two terms in \(a=P_AT\one_E+P_AT\one_{B\setminus E}\) are supported in \(\phi^{-1}(E)\) and its complement in \(A\), respectively. Thus \(P_AT\one_E=a\one_{\phi^{-1}(E)}\). Similarly, \(P_BT^{-1}\one_D=b\one_{\phi(D)}\) for \(D\subseteq A\), since \(\phi(D)=\sigma(D)\cap B\). This proves \eqref{eq:joint} on simple functions. For fixed \(h\in X\), approximate \(h\) in \(X\) by simple \(h_n\), passing to a subsequence on which \(h_n\to h\) and \(P_ATP_Bh_n\to P_ATP_Bh\) almost everywhere. Nonsingularity gives \(h_n\circ\phi\to h\circ\phi\) almost everywhere on \(A\). Similarly for \(k\) and \(\phi^{-1}\). Only the exceptional sets may depend on \(h,k\).

On \(A'=\{t\in A:a(t)=0\}\) we have \(P_{A'}TP_B=0\), so \(A'\) is null since \(\tau(B)\cap A=A\). Likewise \(b\ne0\) almost everywhere on \(B\).

On \(X_A\), \(P_ATP_BT^{-1}\) is multiplication by \(q(t)=a(t)b(\phi(t))\). By \eqref{eq:cheb} with \(k=1\), multiplication by \(2q-1\) is contractive. Testing on indicators gives \(|2q-1|\le1\) almost everywhere, so \(0\le q\le1\). Put \(A'=\{t\in A:q(t)<\eta\}\) and \(B'=\phi(A')\). By \eqref{eq:joint}, \(P_{A'}TP_{B'}T^{-1}\) on \(X_{A'}\) is multiplication by \(q|_{A'}\). This multiplication operator has norm at most \(\eta\) on \(L_2(A',\mu)\). By \eqref{eq:zero}, \(P_{A'}TP_{B'}=P_{B'}T^{-1}P_{A'}=0\), so \(a(t)=b(\phi(t))=0\) almost everywhere on \(A'\). Hence \(\mu(A')=0\).
\end{proof}

Abramovich \cite[Definition~1.1, Theorem~A, and Corollary~1]{Abr} gives a multiplicative representation on Stone spaces. For order-continuous disjointness-preserving operators it holds on the whole domain, without any separability assumption. For the weighted composition representation on the given measure spaces see Weis \cite[Proposition~5.1, (C)$\Rightarrow$(A)]{Weis} and \cite[Lemma~2.2]{KR}. In \eqref{eq:joint} we represent \(P_ATP_B\) and \(P_BT^{-1}P_A\) simultaneously. Proposition~\ref{split} allows us to choose the two changes of variables to be inverses of each other, and Proposition~\ref{local} yields the bounds in \eqref{eq:entries}.

\lead{Kalton's criterion.}In the proof of \cite[Theorem~7.2(b)]{K93}, Kalton selects one term of the atomic representation and verifies condition~\((*)\) of \cite[Proposition~2.3]{K93} on a set of positive measure. Put \(S=(T^{-1})^*\) and \(c=P_AS\one_B\). Since \(S\) and \(T\) have the same support map \(\tau\), for \(F\subseteq B\) we have \(P_AS\one_F=c\one_{\phi^{-1}(F)}\). Hence
\[
 \int_{\phi^{-1}(F)} ac\,d\mu
   =\langle P_AT\one_F,S\one_B\rangle
   =\int_F a(\phi^{-1}(s))b(s)\,d\mu(s).
\]
The last equality follows from \eqref{eq:joint}. By \eqref{eq:entries} the integral lies between \(\eta\mu(F)\) and \(\mu(F)\). Since \(\phi\) is a measure class isomorphism, \(ac>0\) almost everywhere on \(A\). Thus the lattice homomorphisms with weights \(|a|,|c|\) and map \(\phi\) satisfy \((*)\) on every active rectangle with the same constant \(\eta\).

\room{12}\subsection{A uniform bound and the pointwise representation}
\begin{proposition}[A uniform bound on the number of terms]\label{rows}
Let \(X\) be a uniformly convex and uniformly smooth real Banach lattice represented as in Lemma~\ref{rep} on \(\Om=\{0,1\}^{\N}\) with a completed Borel probability measure \(\mu\). Suppose that \(\delta=\is(X)>0\). Put \(\eta=\delta^2/36\).

Fix any \(T\in\iso(X)\) and let \((A_j\times B_j)_j\) be an enumeration of the active rectangles for \(T\) in the partition of Proposition~\ref{split}. For each \(j\), choose a bimeasurable bijection \(\phi_j:A_j\to B_j\) modulo null sets and weight functions \(a_j,b_j\) as in Lemma~\ref{graph}. Then for every \(f\in X\) we have almost everywhere
\[
 (Tf)(t)=\sum_{j:\,t\in A_j} a_j(t)f(\phi_j(t)),\qquad
 (T^{-1}f)(s)=\sum_{j:\,s\in B_j} b_j(s)f(\phi_j^{-1}(s)).
\]
Moreover, almost every point of \(\Om\) belongs to at most \(N=\lfloor1/\eta\rfloor=\lfloor36/\delta^2\rfloor\) of the \(A_j\) and at most \(N\) of the \(B_j\).
The bound \(N\) depends only on \(\is(X)\) and is therefore independent of the choice of \(T\in\iso(X)\).
\end{proposition}
\begin{proof}
Choose disjoint representatives in each of the countably many partitions in Proposition~\ref{split}. If \(i\ne j\) and \(A_i\cap A_j\ne\varnothing\), then \(B_i\cap B_j=\varnothing\), since the rectangles \(A_i\times B_i\) and \(A_j\times B_j\) are disjoint. In particular, for almost every \(t\) the points \(\phi_j(t)\) with \(t\in A_j\) are distinct.

Let \(F\) be a nonempty finite set of indices such that \(D=\bigcap_{j\in F}A_j\) has positive measure. Then the sets \(B_j\), \(j\in F\), are pairwise disjoint. Put \(E=\bigcup_{j\in F}B_j\). Since \(D\subseteq A_j\) for each \(j\in F\), the two identities in \eqref{eq:joint} give, for almost every \(t\in D\),
\[
 (TP_{B_j}T^{-1}\one_D)(t)
   =a_j(t)(T^{-1}\one_D)(\phi_j(t))
   =a_j(t)b_j(\phi_j(t)).
\]
In the second equality we used the nonsingularity of \(\phi_j\) and the fact that \(\phi_j^{-1}(\phi_j(t))=t\in D\). Summing over \(j\in F\) and using \eqref{eq:entries}, we obtain
\[
               P_DTP_ET^{-1}\one_D\ge |F|\eta\,\one_D .
\]
The operator \(P_DTP_ET^{-1}\) is contractive on \(X\), so \(|F|\eta\le1\). Since the family of finite sets of indices is countable, almost every \(t\) belongs to at most \(N\) of the \(A_j\). On the transposed rectangles \(B_j\times A_j\) we have \(b_j(s)a_j(\phi_j^{-1}(s))\ge\eta\) almost everywhere by nonsingularity. Applying the same argument to \(T^{-1}\) thus gives the same bound \(N\) for the \(B_j\).

It remains to prove the two formulas. Fix \(f\in X\). We shall show that for each rectangle \(D\times E\) occurring in the construction in Proposition~\ref{split},
\[
 (TP_E f)(t)=
 \sum_{\substack{j:\,A_j\times B_j\subseteq D\times E\\ t\in A_j}}
       a_j(t)f(\phi_j(t))
 \qquad\text{for almost every }t\in D.
\]
We proceed in reverse order through the successive partitions. On each active rectangle the formula follows from \eqref{eq:joint}, and on each of the remaining rectangles of the final partition both sides vanish.

Suppose the formula holds on the pieces into which \(D\times E\) was divided. If \(D\) was partitioned, we simply use the formula on the piece containing \(t\). If \(E\) was partitioned into sets \(E_m\), order continuity of the norm gives \(P_E f=\sum_m P_{E_m}f\) in \(X\), so
\[
                  TP_E f=\sum_m TP_{E_m}f\quad\text{in }X.
\]
For almost every \(t\in D\), at most \(N\) indices \(j\) satisfy \(t\in A_j\). For each such \(j\) with \(A_j\times B_j\subseteq D\times E\), the set \(B_j\) lies in exactly one \(E_m\). Thus the formulas on \(D\times E_m\) show that at most \(N\) terms \((TP_{E_m}f)(t)\) can be nonzero. Adding these formulas gives exactly the sum over \(j\) for \(D\times E\). Since a subsequence of the partial sums converges almost everywhere to \(TP_E f\), this sum equals \((TP_E f)(t)\) almost everywhere on \(D\).

Taking \(D=E=\Om\) gives the asserted formula for \(Tf\). For \(T^{-1}f\) we interchange the two sides of each rectangle and use the second identity in \eqref{eq:joint}. On a rectangle \(D\times E\) where both restrictions vanish, we have \(P_ET^{-1}P_D=(P_DSP_E)^*=0\), with \(S=(T^{-1})^*\).
\end{proof}

Put \(c_j=P_{A_j}S\one_{B_j}\) on \(A_j\). The measures of Section~\ref{verify} are now explicit. For almost every \(t\),
\[
 \nu_t^T=\sum_{j:\,t\in A_j}a_j(t)\delta_{\phi_j(t)},\qquad
 \nu_t^S=\sum_{j:\,t\in A_j}c_j(t)\delta_{\phi_j(t)}.
\]
Indeed, on each rectangle the restrictions of the measures to \(B_j\) are determined by testing on its intersections with cylinders. The inactive rectangles contribute zero. There are only countably many tests, and for almost every \(t\) both measures vanish on the discarded null set in the second variable. Once the cylinders separate the points \(\phi_j(t)\), the three sums in Section~\ref{verify} stabilize. At \(\phi_j(t)\) the respective masses of the kernels of \(P,Q,R\) are \(a_j(t)c_j(t)\), \(a_j(t)^2\), and \(c_j(t)^2\). In particular, the kernels of \(Q\) and \(R\) are absolutely continuous with respect to that of \(P\) in the sense of \cite[\S3]{K93}, and the inequality between the masses in \cite[Theorem~6.3(b)]{K93} is an equality.

We now prove the pointwise form of the main representation theorem in the Cantor set representation of Lemma~\ref{binary}. This will prove Theorem~\ref{finiteDPO} for separable \(X\). The general case is treated in \S\ref{generalcase}.

\room{13}
\begin{theorem}[Pointwise form of Theorem~\ref{finiteDPO}]\label{weightedform}
With the notation and hypotheses of Proposition~\ref{rows}, let \(i_j(t)\) be the \(j\)-th smallest index \(i\) such that \(t\in A_i\). For \(1\le j\le N\), define \(L_j:X\to X\) by
\[
 (L_jf)(t)=a_{i_j(t)}(t)f(\phi_{i_j(t)}(t))
\]
if \(i_j(t)\) exists, and set \((L_jf)(t)=0\) otherwise.

Then the operators \(L_j\) are contractive and disjointness-preserving, \(\big\|\max_{1\le j\le N}|L_j f|\big\|_X\le\|f\|_X\) for every \(f\in X\), and
\[
  T=\sum_{j=1}^N L_j.
\]
\end{theorem}
\begin{proof}[\textbf{Proof of Theorem~\ref{weightedform}}]
By Proposition~\ref{rows}, almost every \(t\) belongs to at most \(N\) of the \(A_i\). The set on which \(i_j(t)=i\) consists of those \(t\in A_i\) belonging to exactly \(j-1\) of the preceding sets. Thus the \(L_j\) are measurable weighted composition operators and preserve disjointness.

We use the estimate by Rademacher averages from the proof of \cite[Lemma~5.2]{JMST}. There it is applied to a largest term on each piece of a partition. Here the cylinders eventually separate all the terms in almost every row, and the same estimate gives contractivity without rearrangement invariance. For independent symmetric signs \(\epsilon_i\) and real scalars \(c_i\),
\[
 c_i=\Expect\Big[\epsilon_i\sum_{k=1}^m\epsilon_k c_k\Big],
 \qquad \max_{1\le i\le m}|c_i|\le\Expect\Big|\sum_{k=1}^m\epsilon_k c_k\Big|,
\]
since \(\Expect(\epsilon_i\epsilon_k)=0\) for \(i\ne k\).

Let \(D_n\) consist of those \(t\) for which \(\DD_n\) separates the points \(\phi_j(t)\) with \(t\in A_j\). These sets increase to a conull set. Compare the proof of \cite[Lemma~7.40]{PR} for finite sums on \(L_1[0,1]\). For almost every \(t\in D_n\), each cell \(D\in\DD_n\) contains at most one of the points \(\phi_j(t)\) with \(t\in A_j\). Thus the analogue of \(y_n\) in \cite[Lemma~5.2]{JMST} satisfies
\[
 y_n(t)=\max_{D\in\DD_n}|(T\one_D)(t)|=\max_{j:\,t\in A_j}|a_j(t)|,
\]
where the maximum over the empty set is taken to be zero. More generally, for each \(f\in X\) and almost every \(t\in D_n\), the nonzero values of \((T(f\one_D))(t)\) as \(D\) ranges over \(\DD_n\) are precisely the nonzero terms \(a_j(t)f(\phi_j(t))\) with \(t\in A_j\). Giving the cells independent symmetric signs \(\epsilon_D\) and putting \(\epsilon=\sum_D\epsilon_D\one_D\), we obtain
\[
 \one_{D_n}\max_{1\le j\le N}|L_j f|
 =\one_{D_n}\max_{D\in\DD_n}|T(f\one_D)|
 \le\Expect|T(\epsilon f)|.
\]
The right side has norm at most \(\|f\|_X\). By reflexivity the left sides have a weak cluster point in the same ball. On each \(D_m\) it agrees with \(\max_j|L_j f|\), since the restrictions are constant for \(n\ge m\). This proves the estimate and, in particular, the contractivity of each \(L_j\). By Proposition~\ref{rows} and the definition of the \(L_j\), we have \(T=\sum_{j=1}^N L_j\).
\end{proof}

This proves Theorem~\ref{finiteDPO} for separable \(X\). Indeed, we may use Lemmas~\ref{rep}--\ref{binary} and then transfer the \(L_j\) back to \(X\) by the lattice isometry, which preserves disjointness and finite lattice suprema.

\room{6}\lead{Extension to \(L_0(\mu)\).}In the representation of Theorem~\ref{weightedform}, every \(T\in\iso(X)\) extends uniquely to a continuous linear automorphism of \(L_0(\mu)\) for the topology of convergence in measure. Indeed, by Lemma~\ref{graph} the changes of variables in Theorem~\ref{weightedform} are nonsingular on their domains. Thus each \(L_j\) is well defined on \(L_0(\mu)\) and preserves almost everywhere convergence, hence also convergence in measure by the subsequence criterion. Applying this to \(T\) and \(T^{-1}\) gives mutually inverse extensions, since \(X\) contains \(L_\infty(\mu)\), which is dense in \(L_0(\mu)\).

In Kwapie\'n's representation of continuous linear operators on \(L_0(\mu)\) \cite{Kw} (see also Kalton \cite[Theorems~1.1 and~1.2]{K78}), the number of nonzero terms is finite almost everywhere. In Proposition~\ref{rows} the bound \(\lfloor36/\is(X)^2\rfloor\) is uniform over all rotations.

\lead{The constant in the maximum estimate.}Following Kalton \cite[\S9]{K93}, let \(d_n(X)\) and \(e_n(X)\) be the least constants in the respective inequalities
\[
 \sum_{j=1}^n\n{x_j}\le d_n(X)\Big\|\sum_{j=1}^n x_j\Big\|,\qquad
 \Big\|\sum_{j=1}^n x_j\Big\|\le e_n(X)\max_{1\le j\le n}\n{x_j}
\]
for pairwise disjoint \(x_1,\ldots,x_n\in X\). For arbitrary \(g_1,\ldots,g_n\in X\), Kalton \cite[Proposition~9.2]{K93} and Masty\l o \cite[Proposition~2.3]{Mast} give
\[
 \Big\|\max_{1\le j\le n}|g_j|\Big\|_X\le e_n(X)\max_{1\le j\le n}\n{g_j}_X.
\]
Indeed, restrict each \(|g_j|\) to the set where \(j\) is the first index at which the maximum is attained. These restrictions are disjoint and their sum is the maximum. Thus individual contractivity of the \(L_j\) gives the bound \(e_N(X)\n f_X\). The constant \(1\) in Theorem~\ref{weightedform} comes from applying the sign estimate to all the terms in a row of \(T\) simultaneously.

For the nonatomic lattices considered in \S\ref{reduction} below, both \(d_n\) and \(e_n\) grow at least as a positive power of \(n\). Indeed, disjoint unit vectors have distance at least one, so uniform convexity and monotonicity give \(e_2(X)<2\). Since \(X^*\) is uniformly convex, \(d_2(X)=e_2(X^*)<2\) by \cite[Proposition~9.2]{K93}. Grouping disjoint vectors into blocks gives \(d_{mn}\le d_md_n\) and \(e_{mn}\le e_me_n\). Testing on \(n\) disjoint unit vectors gives \(n\le d_ne_n\). Hence \(d_{2^k}\ge(2/e_2)^k\) and \(e_{2^k}\ge(2/d_2)^k\), and both sequences are nondecreasing. Consequently, the growth conditions
\[
 \liminf_{n\to\infty}\frac{d_n(X)}{\sqrt{\log n}}=0
 \qquad\text{or}\qquad
 \liminf_{n\to\infty}\frac{e_n(X)}{\sqrt{\log n}}=0
\]
of \cite[Theorems~9.4--9.6]{K93} both fail here. In the proof of \cite[Theorem~2.6]{Mast}, Masty\l o uses his Theorem~2.5 to verify the first condition for a Calder\'on--Lozanovskii space and then applies \cite[Theorem~9.5]{K93}.

\par\endgroup
\room{7}
\pdfbookmark[2]{A lattice isomorphic to L2 with a rotation that does not preserve disjointness}{lr-example}
\begin{example}[A lattice isomorphic to \(L_2\) with a rotation that does not preserve disjointness]\label{ex:twosummands}
We adapt an example of Li and Randrianantoanina \cite[\S4, Example~1]{LR} to the nonatomic case. Let \(1\le p\le\infty\), \(p\ne2\), with \(1/\infty=0\). For \(p<\infty\), Lacey and Wojtaszczyk \cite[p.~84]{LW} introduced the lattice \(E_p(2)\) and gave an isometry between \(\ell_p^2\) and \(E_p(2)\). In the coordinates of \cite[Definition~2.3]{LR}, which also cover \(p=\infty\), \(E_p(2)\) is \(\R^2\) with the coordinate order and norm
\[
 \|v\|_{E_p(2)}=\|H_pv\|_p,\qquad H_p(s,t)=2^{-1/p}(s+t,s-t).
\]
The isometry \(H_p^{-1}\colon\ell_p^2\to E_p(2)\), given by \(H_p^{-1}(s,t)=2^{1/p-1}(s+t,s-t)\), does not preserve disjointness. As observed in \cite{LR}, the map \((a,b)\mapsto(H_pb,H_p^{-1}a)\) is therefore a rotation of \(\ell_p^2\oplus_2 E_p(2)\) which does not preserve disjointness. We apply it pointwise on
\[
                 Y_p=L_2\big([0,1];\,\ell_p^2\oplus_2 E_p(2)\big).
\]
This rotation takes two disjoint characteristic functions, each supported on half the space, to elements of full support. Every \(T\in\iso(Y_p)\) is a sum of two contractive disjointness-preserving operators, and \(\is(Y_p)=2^{\max\{1/p,\,1-1/p\}}\).

The lattice \(Y_p\) is isomorphic to \(L_2\) for every \(p\) under consideration. It satisfies the assumptions of Theorem~\ref{finiteDPO} precisely for \(1<p<\infty\), \(p\ne2\). For \(p=1\) and \(p=\infty\) the norm is neither uniformly convex nor uniformly smooth.
\end{example}
\begin{proof}
\setlength{\abovedisplayskip}{5pt plus 1pt minus 1pt}
\setlength{\belowdisplayskip}{5pt plus 1pt minus 1pt}
Represent \(Y_p\) on four copies of \([0,1]\), each of measure \(1/4\). The rotation \((u,v)\mapsto(H_pv,H_p^{-1}u)\) takes the disjoint elements \((\widebar{e_1},\widebar{e_1}), (\widebar{e_2},\widebar{e_2})\in Y_p\) to elements of full support in \(Y_p\), where \(e_1,e_2\) are the coordinate vectors in \(\R^2\) and \(\widebar{e_i}\colon[0,1]\to\R^2\) denotes the constant function \(\widebar{e_i}(t)=e_i\).

On \(\{0,1\}^{\N}\) with the completed fair product measure, the first two digits select the copy and the rest give the binary expansion of the point in that copy. Equivalence of norms in dimension four gives equivalence with the scalar \(L_2\) norm.

To study an arbitrary rotation, put \(A=[0,1/2)\), \(B=[1/2,1]\). The map \((u,v)\mapsto x\) given by
\[
 x(r)=\begin{cases}\sqrt2\,u(2r),&r\in A,\\ \sqrt2\,v(2r-1),&r\in B,\end{cases}
\]
is a lattice isometry onto \(L_2(A;\ell_p^2)\oplus_2 L_2(B;E_p(2))\). Thus \(x(r)=(x_1(r),x_2(r))\). We call \(\{r:x(r)\ne0\}\) the \emph{outer support} of \(x\). Applying \(H_p\) on \(B\) and leaving \(x\) unchanged on \(A\) gives a linear isometry onto \(L_2([0,1];\ell_p^2)\) which preserves outer supports. For \(1<p<\infty\) this space is uniformly convex and uniformly smooth.

\lead{Recognizing outer supports.}
In \(L_2([0,1];\ell_p^2)\) write \(\Phi(z)=\|z\|^2\). We claim that \(x,y\) have disjoint outer supports if and only if for every \(z\) in this space and every \(s,t\in\R\),
\begin{equation}\label{eq:outer-supports}
       \Phi(z+sx+ty)-\Phi(z+sx)-\Phi(z+ty)+\Phi(z)=0.
\end{equation}
Necessity follows by pointwise cancellation. For sufficiency, put \(q(a)=\|a\|_p^2\), \(\Delta_a q(w)=q(w+a)-q(w)\), and \(G_r(w)=\Delta_{sx(r)}\Delta_{ty(r)}q(w)\). Subtracting \eqref{eq:outer-supports} for \(z=0\) from the same identity for \(z=\one_E w\), where \(w\in\R^2\), gives
\[
              \int_E\big(G_r(w)-G_r(0)\big)\,dr=0 .
\]
Since \(E\) is arbitrary, \(G_r(w)=G_r(0)\) almost everywhere. By continuity and a countable dense set of triples \((w,s,t)\), this holds for all triples off a single null set. Fix such an \(r\), and put \(a=x(r)\), \(b=y(r)\), and \(c(s,t)=G_r(0)\). Since \(G_r\) is constant,
\[
 c(s+s',t)=\Delta_{sa}\Delta_{tb}q(0)+\Delta_{s'a}\Delta_{tb}q(sa)
          =c(s,t)+c(s',t).
\]
Likewise \(c\) is additive in \(t\), so \(c(s,t)=st\,c(1,1)\) by continuity.

If \(a,b\) are linearly independent, they form a basis and \(q(sa+tb)=s^2q(a)+st\,c(1,1)+t^2q(b)\) is a quadratic form on the whole plane. If \(b=\lambda a\) with \(\lambda\ne0\) and \(a\ne0\), take \(s=h\), \(t=-h/\lambda\). Then
\[
            q(w+ha)+q(w-ha)-2q(w)=2h^2q(a).
\]
For \(d\) linearly independent of \(a\), the continuous function \(u\mapsto q(d+ua)-u^2q(a)\) satisfies the midpoint identity and is affine. By homogeneity \(q\) is again quadratic on the whole plane. Thus in either case the norm of \(\ell_p^2\) would be Euclidean, contrary to \(p\ne2\). This proves the claim.

\room{9}\lead{The two summands.}Since \eqref{eq:outer-supports} involves only the norm and vector operations, each \(T\in\iso(Y_p)\) preserves disjointness of outer supports in the two-coordinate representation. Let \(P_j\) select coordinate \(j\). For disjoint \(x,y\), the vectors \(P_jx,P_jy\) have disjoint outer supports, and hence so do \(TP_jx,TP_jy\). Thus \(T=TP_1+TP_2\) is a sum of two disjointness-preserving contractions. In fact,
\[
 \max\{|TP_1x|,|TP_2x|\}=\tfrac12\big(|Tx|+|T(P_1-P_2)x|\big),
\]
and \(P_1-P_2\) is a sign change. Thus the two terms satisfy the estimate in Theorem~\ref{finiteDPO}.

\lead{The separation constant.}
Work in \(L_2([0,1];\ell_p^2)\) and put \(c_p=2^{\max\{1/p,1-1/p\}}\). The pointwise quarter turn \((s,t)\mapsto(-t,s)\) has distance at most \(\sqrt2\,2^{|1/p-1/2|}=c_p\) from the identity by comparison with the Euclidean norm. For the lower bound use the four unit vectors
\[
 \mathcal V=\begin{cases}
 \{\pm e_1,\pm e_2\},&1\le p<2,\\
 2^{-1/p}\{(\pm1,\pm1)\},&2<p\le\infty .
 \end{cases}
\]
Distinct members have distance at least \(c_p\). Every linear isometry of \(\ell_p^2\) permutes them. Indeed the linear isometries of \(\ell_p^2\) are signed permutations by \cite[Theorem~3.1]{Lam} for \(p<\infty\), and by duality for \(p=\infty\).

Fix \(S\ne I\) in the isometry group of this \(L_2\) space. The functions supported on a measurable set \(E\) are exactly those with outer support disjoint from that of \(\one_{E^c}e_1\). Applying the claim to \(S,S^{-1}\), we see that \(S\) carries these subspaces onto one another and induces a Boolean automorphism \(\theta\) of the measurable sets modulo null sets. If \(\theta\) fixes every subset of \(E\), then \(S\) acts on \(E\) by a measurable family of signed permutations. Indeed, take the images of \(\one_E e_1,\one_E e_2\) as columns. Since \(S(\one_F x)=\one_F Sx\) for \(F\subseteq E\), testing rational linear combinations on all such \(F\) gives a pointwise isometry almost everywhere. Simple approximation finishes the argument. If \(\theta=I\), there exists a \(v\in\mathcal V\) which is moved on a set \(E\) of positive measure. Testing on \(\one_Ev\) gives \(\|I-S\|\ge c_p\).

If \(\theta\ne I\), consider the integers \(n\ge2\) for which there exists a set \(E\) of positive measure with \(E,\theta E,\ldots,\theta^{n-1}E\) pairwise disjoint. Such an \(E\) exists for \(n=2\) by taking \(F\setminus\theta F\) for a moved set \(F\), passing to its complement if necessary. If \(n\) is unbounded, for a unit vector \(u\) supported on \(E\) put \(x=\sum_{j=0}^{n-1}(-1)^j S^ju\). Then \(\|x\|^2=n\) and \(\|x-Sx\|^2\ge4(n-1)\) by restriction to the last \(n-1\) sets. Hence \(\|I-S\|=2\).

If there exists a largest such \(n\), then \(\theta^n F=F\) for every \(F\subseteq E\). Indeed, \(\theta^n F\) is disjoint from \(\theta E,\ldots,\theta^{n-1}E\). Thus \(F\setminus\theta^n F\), if of positive measure, would give \(n+1\) disjoint sets. Applying the same argument to \(\theta^{-1}\) gives the reverse inclusion. Shrink \(E\) to a set of positive measure where \(S^n\) acts by a fixed signed permutation \(D\). Choose \(v_0,\dots,v_{n-1}\in\mathcal V\) with consecutive members distinct and \(Dv_{n-1}\ne v_0\). At most two choices are excluded at the last step. Put \(x=\sum_{j=0}^{n-1}S^j(\one_Ev_j)\). Then \(\|x\|^2=n|E|\). Collecting the terms of \(x-Sx\) on the \(n\) disjoint sets gives
\[
 \|x-Sx\|^2=|E|\Big(\|v_0-Dv_{n-1}\|_p^2+\sum_{j=1}^{n-1}\|v_j-v_{j-1}\|_p^2\Big)
 \ge c_p^2\|x\|^2.\qedhere
\]
\end{proof}

\room{9}\lead{The constants \(d_n\) and \(e_n\) in Example~\ref{ex:twosummands}.}Put \(Z_p=Y_p\oplus_2 L_2[0,1]\) and \(D=2^{|1/p-1/2|}\). We claim that for every \(n\ge2\)
\[
 d_n(Y_p)=e_n(Y_p)=d_n(Z_p)=e_n(Z_p)=D\sqrt n.
\]
In particular, \(d_2(Y_p)=e_2(Y_p)=\is(Y_p)\), whereas \(\is(Z_p)=0\).

Indeed, for pairwise disjoint vectors in either lattice,
\[
 D^{-1}\Big(\sum_j\n{x_j}^2\Big)^{1/2}
 \le\Big\|\sum_j x_j\Big\|
 \le D\Big(\sum_j\n{x_j}^2\Big)^{1/2}.
\]
At each point in either two-dimensional summand, at most two vectors are nonzero. If there are two, they occupy distinct coordinates. The ratio of the \(\ell_p^2\) norm to the Euclidean norm lies between \(1\) and \(2^{1/p-1/2}\), in either order. For \(E_p(2)\) the corresponding endpoints are \(1\) and \(2^{1/2-1/p}\), since \(2^{-1/2}(s+t,s-t)\) is an orthogonal change of coordinates. In both lattices the coordinate vectors have norm one. Squaring, adding, and integrating gives the inequalities. It follows that \(d_n,e_n\le D\sqrt n\).

For equality, divide \([0,1]\) into \(n\) intervals of equal length. In one two-dimensional summand put \(x_j=\sqrt{n/2}\,e_1\) and \(x_{j+1}=\sqrt{n/2}\,e_2\) on the \(j\)-th interval, with indices taken modulo \(n\), and put the other vectors equal to zero there. These are disjoint unit vectors. The two choices of summand give
\[
 \Big\|\sum_j x_j\Big\|=\sqrt{n/2}\,2^{1/p}
 \quad\text{and}\quad
 \Big\|\sum_j x_j\Big\|=\sqrt{n/2}\,2^{1-1/p},
\]
respectively. The larger value gives equality for \(e_n\) and the smaller for \(d_n\).

Plane rotations on the scalar \(L_2\) summand give \(\is(Z_p)=0\). Moreover, on this summand take an orthogonal operator carrying a sequence of normalized indicators of disjoint intervals onto the Rademacher functions. Both orthogonal complements are infinite dimensional, as is seen by taking mean-zero functions on the individual intervals and pairwise products of distinct Rademacher functions, respectively. Extend the operator by the identity on \(Y_p\). The extension cannot be a sum of \(m\) disjointness-preserving operators for any \(m\). Otherwise, at almost every point at most \(m\) of the images of the disjoint indicators could be nonzero, whereas all the Rademacher functions have modulus one.

Thus, even among uniformly convex and uniformly smooth lattices isomorphic to Hilbert space (take \(1<p<\infty\), \(p\ne2\)), the two sequences of constants determine neither separation of the rotation group nor whether every rotation is a finite sum of disjointness-preserving operators.

\room{14}\subsection{The general case and proof of Theorem~\ref*{finiteDPO}}\label{generalcase}
We return to the hypotheses of Theorem~\ref{finiteDPO}. Let \(T\in\iso(X)\), \(S=(T^{-1})^*\), \(\delta=\is(X)>0\), \(\eta=\delta^2/36\), and \(N=\lfloor1/\eta\rfloor\). Our first object is to show that for any pairwise disjoint \(x_1,\ldots,x_k\in X\),
\[
                  \bigwedge_{j=1}^k |Tx_j|\ne0\quad\Longrightarrow\quad k\le N.
\]
The vectors \(x_j\) and \(Tx_j\) all belong to a single principal band. We can therefore work on a finite measure space. There are two points to take into account. The band need not be invariant under \(T\), and the separation hypothesis concerns the rotations of \(X\).

\lead{Restriction to a principal band.}Let \(H\) be a nonzero principal band of \(X\) and put \(P=P_H\). Identify \(H^*\) with \(P^*X^*\). By Lemmas~\ref{rep} and~\ref{normalized} we may represent \(H,H^*\) on a probability space \((\Om,\Sigma,\mu)\) so that a normalized weak unit of \(H\) and its norming functional are both represented by \(\one\). Write \(J\) for the normalized duality map of \(X\). Its restriction to \(H\) is the normalized duality map of \(H\), since a norming functional on \(H\) extends by zero on \(H^d\) without increasing its norm. In particular \(J\one=\one\) in these identifications. For measurable \(D\subseteq\Om\) we regard \(P_D\) as a band projection on \(X\) by extending it by zero on \(H^d\). We use \(P_D\) also for the corresponding multiplication operator on \(H^*\).

For \(x\in X\), \(P^*Jx\) has the same sign and support as \(Px\). Indeed, for every band projection \(F\) on \(X\), applying Lemma~\ref{normalized} to \(I-2F\) and using injectivity of \(J\) gives
\[
                         Fx=0\quad\Longleftrightarrow\quad F^*Jx=0.
\]
On the set where \(Px\ge0\), adding to \(x\) a positive vector of \(H\) supported there can only increase the norm. Differentiating \(\tfrac12\n{\cdot}^2\) at \(x\) gives \(P^*Jx\ge0\) there. Apply the same argument to \(-x\). Since \(J\) is onto, we also have \(J(P_DX)=P_D^*X^*\).

\room{9}\begin{lemma}[Finite variation on a principal band]\label{compressedvariation}
Let \(R=PT|_H\) and \(U=PT^{-1}|_H\). With the notation of \eqref{eq:variation} on \(H\) and \(H^*\), the functions \(v_R,v_U,v_{R^*}\), and \(v_{U^*}\) are finite almost everywhere.
\end{lemma}
\begin{proof}
We indicate the changes in the proofs of Lemma~\ref{lem:generating} and Proposition~\ref{prop:variation}. The analogue of \eqref{eq:wf} involves an additional parameter \(z\in H^d\). For each positive simple function \(f\) on \(\Om\) bounded away from zero and each such \(z\) put
\[
 g_{f,z}=P^*J(f+z),\qquad r_{f,z}=\frac{g_{f,z}}{f},\qquad
 w_{f,z}=\frac{r_{f,z}}{1+r_{f,z}} .
\]
All three functions are strictly positive and finite almost everywhere.

\lead{The generating family.}Let \(\mathcal A\) be the completed \(\sigma\)-algebra generated by all the \(w_{f,z}\). We claim that \(\mathcal A=\Sigma\) modulo null sets. The first part of the proof of Lemma~\ref{lem:generating} applies to \(C=\E^\mu_{\mathcal A}\) on \(H\). Indeed, for every positive \(\mathcal A\)-measurable simple \(v\) bounded away from zero, \(Jv=vr_{v,0}\) is \(\mathcal A\)-measurable. Thus \(Jv(Ch)=Jv(h)\) for bounded \(h\ge0\), whence \(\n v\le\n h+\n{v-Ch}\). Approximation of \(Ch\) by such \(v\), positivity, and density give contractivity on \(H\).

If the claim fails, choose \(D\) with \(C\one_D\ne\one_D\) and extend \(B=CP_D-P_DC\) by zero on \(H^d\). Then \(B\one\ne0\). Put \(y=\epsilon f\) for a measurable sign \(\epsilon\) on \(\Om\). Changing signs on \(H\) and fixing \(H^d\) gives \(P^*J(y+z)=r_{f,z}y\). As in Lemma~\ref{lem:generating},
\[
 J(y+z)\big(B(y+z)\big)
       =\lim_{m\to\infty}\int (r_{f,z}\wedge m)y\,By\,d\mu=0 .
\]
Indeed \(B\) is skew-adjoint on \(L_2(\mu)\) and commutes with the bounded \(\mathcal A\)-measurable multipliers. Also \(By\) is bounded and \(r_{f,z}y\) is integrable. Since \(z\) ranges over \(H^d\), the vectors \(y+z\) are dense in \(X\). Thus \(B\in\gr(X)\) by the last argument in the proof of Lemma~\ref{lem:generating}, a contradiction. This is where the additional parameter \(z\) is needed.

\lead{The signed sums.}Suppose that \(Z=\{v_R=\infty\}\) has positive measure. Fix \(f,z\) as above and two measurable signs \(\epsilon,\epsilon'\) on \(\Om\). Write \(g=g_{f,z}\), \(g'=(I-P^*)J(f+z)\). As in Proposition~\ref{prop:variation}, take refining partitions \(\pi_n\) on which \(f,\epsilon,\epsilon'\) are constant on each cell and for which the sums in \eqref{eq:variation} increase to \(v_R\). Use the following two families, each with one extra term.
\[
\begin{array}{lll}
 a_D=R(f\one_D), & b_D=U^*(g\one_D) & (D\in\pi_n),\\
 a_*=PTz,       & b_*=P^*Sg'. &
\end{array}
\]
For every choice of signs the corresponding sums are \(PTx\) and \(P^*J(Tx)\), where
\(x=\sum_{D\in\pi_n}\epsilon_D f\one_D+\epsilon_*z\).
Indeed \(J(Tx)=SJx\), \(U^*=P^*S|_{H^*}\), and \(Jx\) is obtained from \(J(f+z)\) by the same change of signs. Thus \eqref{eq:sgn} holds almost everywhere, and on \(Z\) the sum of the absolute values of the \(a\)'s tends to infinity. The Rademacher estimate in Proposition~\ref{prop:variation} bounds the integral of the sum of the two square functions by \(2\sqrt3\,\n{f+z}\), since \(\n x=\n{f+z}\). By Fatou's lemma, for almost every \(t\) both square functions are bounded along the same subsequence, which may depend on \(t\).

Take \(\epsilon_*=1\). For \(\xi=\epsilon,\epsilon'\) the two sums on \(Z\) are independent of \(n\), namely
\[
 u_\xi=P_ZPT(\xi f+z),\qquad v_\xi=P_ZP^*S(\xi g+g').
\]
Lemma~\ref{lem:signs} gives \(v_\epsilon u_{\epsilon'}=v_{\epsilon'}u_\epsilon\) almost everywhere. The essential union of the supports of the \(u_\epsilon\) is \(Z\). Indeed \(u_\epsilon-u_{-\epsilon}=2P_ZR(\epsilon f)\), and the \(\epsilon f\) span the simple functions. On any uncovered part of \(Z\) we would have \(v_R=0\).

Choosing countably many of these supports as in Proposition~\ref{prop:variation} gives a finite strictly positive \(\lambda_{f,z}\) on \(Z\) with \(v_\epsilon=\lambda_{f,z}u_\epsilon\) almost everywhere for each sign \(\epsilon\). Subtracting the identities for \(\epsilon\) and \(-\epsilon\) eliminates the extra terms. By linearity and uniform approximation as in \eqref{eq:mult}, we obtain
\[
            P_Z U^*(gh)=\lambda_{f,z}P_Z R(fh)
                 \qquad(h\in L_\infty(\mu)).
\]
Putting \(w=w_{f,z}\), we have \(w=g(1-w)/f\). Apply the last identity with \((\one,0)\) and \(wh\), then with \((f,z)\) and \((1-w)h/f\), to get
\[
 \lambda_{\one,0}P_ZR(wh)=P_ZU^*(wh)
                     =\lambda_{f,z}P_ZR((1-w)h).
\]
It follows that \(P_ZR M_w=M_sP_ZR\) on \(H\), where \(s=\lambda_{f,z}/(\lambda_{\one,0}+\lambda_{f,z})\) on \(Z\) and \(s=0\) elsewhere. The argument following \eqref{eq:bounded}, with the generating family just proved, shows that \(P_ZR\) preserves disjointness. Hence \(v_R=|R\one|\) almost everywhere on \(Z\), a contradiction.

Apply the same argument to \(T^{-1}\). By reflexivity every rotation of \(X^*\) is an adjoint, so \(\is(X^*)=\delta\). The band \(P^*X^*\) is principal, with weak unit \(\one\) in the same model. Applying the result to \(T^*\) and \(S\) on \(X^*\) proves the remaining assertions.
\end{proof}

\room{10}\begin{lemma}[A lower bound on a subrectangle]\label{bandrectangle}
Let \(D,E\) be measurable sets in the representation of \(H\) and suppose that \(P_DTP_E\ne0\). There are sets \(A\subseteq D\) and \(B\subseteq E\) of positive measure such that on \(P_AX\) the operator \(P_ATP_BT^{-1}\) is multiplication by a function \(q\) satisfying \(\eta\le q\le1\) almost everywhere.
\end{lemma}
\begin{proof}
Use the notation of Lemma~\ref{compressedvariation}. Put
\(\tau(E)=\{v_R(E)>0\}\) and \(\sigma(D)=\{v_U(D)>0\}\).
As in Proposition~\ref{split}, these are the essential unions of the supports of the images of \(P_EX\) under \(R\) and of \(P_DX\) under \(U\), respectively. Since \(J(P_EX)=P_E^*X^*\) and \(JT=SJ\), we have, modulo null sets,
\[
 D\cap\tau(E)=\varnothing
 \ \Longleftrightarrow\ P_DTP_E=0
 \ \Longleftrightarrow\ P_D^*SP_E^*=0
 \ \Longleftrightarrow\ E\cap\sigma(D)=\varnothing .
\]

By Lemma~\ref{compressedvariation} we may take \(D_0\subseteq D\), \(E_0\subseteq E\) and \(m\ge1\) so that \(P_{D_0}TP_{E_0}\ne0\) and
\[
 v_R,v_{U^*}\le m\ \text{on }D_0,\qquad
 v_U,v_{R^*}\le m\ \text{on }E_0 .
\]
Indeed the projections obtained by imposing these bounds increase strongly to \(P_D,P_E\) as \(m\to\infty\). Put \(b=\eta/m\). For \(F\subseteq D_0\) let
\(G=E_0\cap\{v_U(F)+v_{R^*}(F)\le b\}\).
Lemma~\ref{schur} applied on \(H\) and \(H^*\) gives \(L_2\) extensions of \(P_GUP_F\) and \(P_GR^*P_F\) of norm at most \(\sqrt{mb}\). By adjointness the same bound holds for \(P_FRP_G\). As in the proof of Lemma~\ref{vanish}, the product of the extensions of \(P_FRP_G\) and \(P_GUP_F\) agrees on bounded functions supported on \(F\) with \(P_FTP_GT^{-1}\) and has norm at most \(mb=\eta\). Apply Proposition~\ref{local} on \(X\) to get \(P_GT^{-1}P_F=0\). Thus
\[
                v_U(F)+v_{R^*}(F)>b
                  \quad\text{almost everywhere on } E_0\cap\sigma(F).
\]
Consequently, for disjoint \(F_1,\ldots,F_k\subseteq D_0\) a positive intersection \(E_0\cap\bigcap_i\sigma(F_i)\) requires \(kb<2m\), by addition of these inequalities.

Choose the largest such \(k\) and corresponding \(F_i\). We have \(k\ge1\). Put
\[
 B=E_0\cap\bigcap_{i=1}^k\sigma(F_i),\qquad A=F_1\cap\tau(B).
\]
Then \(A\) has positive measure by the initial equivalence. If \(C,C'\subseteq A\) are disjoint, the sets \(\sigma(C)\) and \(\sigma(C')\) are disjoint on \(B\), since otherwise we could replace \(F_1\) by \(C,C'\). Hence
\[
 P_{C'}TP_BT^{-1}P_C=P_{C'}TP_{B\cap\sigma(C)}T^{-1}P_C=0.
\]
Indeed \(P_BT^{-1}P_C\) takes values supported in \(B\cap\sigma(C)\), and \(P_{C'}TP_{B\cap\sigma(C)}=0\) by the same equivalence.

It follows that \(P_ATP_BT^{-1}\) on \(P_AX\) commutes with every band projection there. It acts on indicators by multiplication by \(q=P_ATP_BT^{-1}\one_A\). Contractivity gives \(|q|\le1\) by testing on level sets, so the formula extends by density. The compression of \((2P_A-I)T(2P_B-I)T^{-1}\) to \(P_AX\) is multiplication by \(2q-1\), whence \(0\le q\le1\). On \(C=\{t\in A:q(t)<\eta\}\) the compression of \(TP_BT^{-1}\) has \(L_2\)-norm at most \(\eta\). By Proposition~\ref{local}, \(P_CTP_B=0\). Since \(C\subseteq\tau(B)\), \(C\) is null.
\end{proof}

For a positive integer \(n\), an operator \(L\) is called \emph{\(n\)-disjoint} if \(\bigwedge_{i=1}^{n+1}|Lx_i|=0\) whenever the \(x_i\) are pairwise disjoint. Bernau, Huijsmans, and de Pagter \cite[Theorem~6]{BHP} proved that an order bounded \(n\)-disjoint operator with values in a Dedekind complete vector lattice is a sum of \(n\) disjointness-preserving operators (see also \cite[Definition~3.7.1 and Theorem~3.7.7]{KK}). We give the decomposition directly to obtain the maximum estimate without assuming order boundedness.

\room{9}\begin{proof}[\phantomsection\label{proofrepresentation}\textbf{Proof of Theorem~\ref{finiteDPO}}]
Write \([x]=\{x\}^{dd}\) for the principal band generated by \(x\).

\lead{Every rotation is \(N\)-disjoint.}Let \(x_1,\ldots,x_k\) be pairwise disjoint and suppose that \(\bigwedge_{j=1}^k|Tx_j|\ne0\). Take
\[
                  H=\Big[\sum_{j=1}^k\big(|x_j|+|Tx_j|\big)\Big].
\]
In the representation of \(H\) let \(A_0=\bigcap_j\supp Tx_j\) and \(E_j=\supp x_j\). Starting with \(A_0\), choose successively sets \(A_j\subseteq A_{j-1}\) and \(B_j\subseteq E_j\) of positive measure by Lemma~\ref{bandrectangle}. This is possible since \(P_{A_{j-1}}TP_{E_j}x_j=P_{A_{j-1}}Tx_j\ne0\). On \(A=A_k\) each of the \(k\) lower bounds still holds. Since the \(B_j\) are disjoint, putting \(B=\bigcup_j B_j\) gives
\[
 P_ATP_BT^{-1}\one_A=\sum_{j=1}^kP_ATP_{B_j}T^{-1}\one_A
                    \ge k\eta\,\one_A .
\]
Contractivity gives \(k\eta\le1\), as desired.

\lead{Decomposition on disjoint bands.}In any nonzero band \(F\) choose the largest \(k\) for which there exist disjoint \(x_1,\ldots,x_k\) such that
\[
                    A=F\cap\bigcap_{j=1}^k[Tx_j]\ne\{0\}.
\]
Surjectivity gives \(k\ge1\), and the first part gives \(k\le N\). Indeed, in the principal band generated by \(\sum_j|Tx_j|\), the intersection of the bands \([Tx_j]\) corresponds to the common support of the \(Tx_j\).

Put \(E_j=[x_j]\). Then \(P_AT\) vanishes on \((\bigvee_j E_j)^d\), since otherwise one more vector could be added on a nonzero subband of \(A\). Moreover \(P_ATP_{E_j}\) preserves disjointness. Otherwise there would be disjoint \(u,v\in E_j\) with \(|P_ATu|\wedge |P_ATv|\ne0\). Replacing \(x_j\) by \(u,v\) would contradict maximality. Thus \(P_AT=\sum_{j=1}^k P_ATP_{E_j}\).

Take a maximal disjoint family \(\mathcal D\) of bands \(A\) obtained in this way. Its supremum is \(X\), since the construction applies to any nonzero complementary band. Write \(E_{Aj}\) for the corresponding bands \(E_j\), adding zero bands to complete each list to \(N\).

\lead{The maximum estimate.}For a finite \(\mathcal F\subseteq\mathcal D\) put
\[
 L_{j,\mathcal F}x=\sum_{A\in\mathcal F}P_ATP_{E_{Aj}}x
             \qquad(1\le j\le N).
\]
Let \(\pi\) be the finite partition of \(X\) into bands generated by all the \(E_{Aj}\) with \(A\in\mathcal F\). For fixed \(A,j\) the vectors \(P_ATP_Cx\) with \(C\in\pi\), \(C\subseteq E_{Aj}\), are disjoint. Their sum is \(P_ATP_{E_{Aj}}x\), so the modulus of this sum is the supremum of their moduli. Since the \(A\)'s are disjoint, for independent symmetric signs \(\epsilon_C\) we obtain
\[
 \bigvee_{j=1}^N|L_{j,\mathcal F}x|
      \le \bigvee_{C\in\pi}|TP_Cx|
      \le \Expect\Big|T\sum_{C\in\pi}\epsilon_C P_Cx\Big| .
\]
The second inequality follows by multiplying the signed sum by \(\epsilon_C\) before averaging, as in Theorem~\ref{weightedform}. The right side has norm at most \(\n x\).

For fixed \(x\), direct the finite subsets \(\mathcal F\) by inclusion. By reflexivity the bounded net of \(N\)-tuples has a weakly convergent subnet. Its limit \((L_jx)_{j=1}^N\) satisfies \(P_AL_jx=P_ATP_{E_{Aj}}x\) for every \(A\in\mathcal D\). These identities determine \(L_jx\) uniquely and give linearity, preservation of disjointness, and \(\sum_j L_jx=Tx\). Finally \(\sum_{A\in\mathcal F}P_A\) converges strongly to \(I\) by order continuity. Thus \(L_{j,\mathcal F}x\to L_jx\) in norm, and the maximum estimate follows.
\end{proof}

\Needspace{13\baselineskip}\section{\separationtitle}\label{lift}
We now apply the main representation theorem and its pointwise form to Mazur's rotation problem. The proofs of Theorems~\ref{A} and~\ref{H} share the reduction in \S\ref{reduction} and the proof that the isometry separation constant is positive (Proposition~\ref{gap}).

\room{13}\subsection{Reduction to a separable lattice with trivial Lie algebra}\label{reduction}
Suppose that Theorem~\ref{A} or Theorem~\ref{H} is false. In Theorem~\ref{A} separability is assumed. For Theorem~\ref{H} take \(x,y\) violating the parallelogram law. By \cite[Lemma~5.2]{complex} with \(D=\{x,y\}\) and \(\mathcal T=\varnothing\), a separable almost transitive closed sublattice contains this pair and inherits an equivalent Hilbert norm. Thus in either case we can take our counterexample \(X\) to be separable and reflexive. It is infinite dimensional, since in finite dimensions the rotation group is compact, almost transitivity implies transitivity, and Mazur's theorem \cite{Maz} applies. In particular \(X\) has a weak unit and order-continuous norm.

We distinguish the two assumptions on this space by writing
\[
 \begin{array}{ll}
 \mathrm{(TR)}& X\text{ is transitive and reflexive},\\
 \mathrm{(ATH)}& X\text{ is almost transitive and isomorphic to a Hilbert space}.
 \end{array}
\]
In both cases \(X\) is almost transitive and is assumed not to be isometric to a Hilbert space. Applying \cite[Theorem~1.5(i)]{complex} in case \(\mathrm{(TR)}\) and \cite[Theorem~1.5(iii)]{complex} in case \(\mathrm{(ATH)}\), we obtain
\begin{equation}\label{nog}
                           \gr(X)=\{0\}.
\end{equation}
Under \(\mathrm{(TR)}\), \(X\) is superreflexive by a theorem of Cabello S\'anchez \cite[Theorem~2.1]{CS98}. Under \(\mathrm{(ATH)}\), this follows from the fact that \(X\) is isomorphic to a Hilbert space. Since \(X\) is almost transitive in both cases, it follows from a theorem of Finet \cite[\S II]{Finet} that the given norm is uniformly convex and uniformly smooth.

We next show that the measure in our representation is nonatomic. Choose a normalized weak unit \(u\) of \(X\) and apply Lemma~\ref{normalized}. If the resulting probability measure had an atom \(A\), the projection \(P_A\) would have rank one. Hence \(I-2P_A\) would be an isometric reflection. Since \(X\) is almost transitive, it would be isometric to a Hilbert space by \cite[Theorem~2]{ZS}, \cite[Theorem~2(a)]{SZ}. One can also apply \cite[Theorem~1.1]{R2} to the contractive projection \(I-P_A\) onto a hyperplane. Thus the model of Lemma~\ref{binary} is nonatomic, with \(u=\one\) and \(J\one=\one\).

To apply Theorem~\ref{finiteDPO} in case \(\mathrm{(TR)}\) and Proposition~\ref{rows} in case \(\mathrm{(ATH)}\), it remains to prove that \(\is(X)>0\).

\subsection{Band projections in the commutant of the Lie algebra}
We recall two facts about the Lie algebra of rotations.

\begin{lemma}[{\cite[Lemma~2.9]{complex}} Band restrictions and off-diagonal terms]\label{off}
Let \(Y\) be a real Banach space. Then \(\gr(Y)\) is a norm-closed real linear space, invariant under conjugation by rotations and closed under brackets \([B,C]=BC-CB\). If \(P\) is a contractive projection, then \(PB|_{PY}\in\gr(PY)\) for \(B\in\gr(Y)\). If \(Y\) is a Banach lattice and \(P,Q\) are disjoint band projections on \(Y\), then for every \(B\in\gr(Y)\),
\begin{equation}\label{eq:off}
                         PBQ+QBP\in\gr(Y).
\end{equation}
If \(PBQ=0\) for some \(B\in\gr(Y)\), then also \(QBP=0\).
\end{lemma}

\begin{lemma}[{\cite[Lemma~3.1]{complex}}]\label{comm}
Let \(Y\) be an almost transitive real Banach lattice with order-continuous norm and \(\gr(Y)\ne\{0\}\). If a band projection \(P\) commutes with every \(B\in\gr(Y)\), then \(T^{-1}PT\) is a band projection for every \(T\in \iso(Y)\).
\end{lemma}

We shall apply the following lemma to an ultrapower in the proof of Proposition~\ref{gap}. The lemma requires no transitivity.

\room{11}\begin{lemma}[Extending a separation of two bands]\label{extend}
Let \(Y\) be a real Banach lattice with order-continuous norm. Then for every band projection \(P\) there exists a \emph{least} band projection \(W_P\ge P\) commuting with every \(B\in\gr(Y)\). Its range is
\[
 M_P=\overline{\spn}\bigl(PY\cup\{BPy:B\in\gr(Y),\ y\in Y\}\bigr).
\]
Moreover, for every band projection \(Q\) disjoint from \(P\), we have
\[
 QBP=0\quad(B\in\gr(Y))\quad\Longleftrightarrow\quad QW_P=0.
\]
\end{lemma}
\begin{proof}
For any band projection \(F\), the isometry \(U=I-2F\) commutes with \(P\) and \(U(BPy)=(UBU^{-1})PUy\). Thus \(U M_P=M_P\), so \(FM_P\subseteq M_P\). Hence \(M_P\) is a closed ideal, since any vector dominated in modulus by \(|z|\), \(z\in M_P\), is a norm limit of simple multiples of \(z\) in its principal band. Order continuity makes it a projection band. Write \(W_P\) for its projection.

Fix \(C\in\gr(Y)\). Put \(S=I-2P\) and write \(C=C_0+C_1\), where \(C_0,C_1\in\gr(Y)\) are given by
\[
 C_0=\tfrac12(C+SCS),\qquad C_1=\tfrac12(C-SCS)=PC(I-P)+(I-P)CP.
\]
Since \(C_0P=PC_0\), it preserves \(PY\), and
\[
 C_0BPy=[C_0,B]Py+BP C_0y\in M_P.
\]
Thus \(C_0M_P\subseteq M_P\). Also \(C_1Y\subseteq M_P\), since \(PC(I-P)Y\subseteq PY\) and \((I-P)CPy=CPy-PCPy\in M_P\). Hence \(CM_P\subseteq M_P\).

Put \(W=W_P\) and \(N=I-W\). Then \(NCW=0\). Lemma~\ref{off} applied to \(N,W\) gives \(WCN=0\) as well. Thus \(CW=WC\).

Every band projection above \(P\) commuting with every \(B\in\gr(Y)\) fixes \(PY\) and each \(B(PY)\) pointwise. This proves minimality. Since \(QP=0\), the displayed equivalence follows from the formula for \(M_P\).
\end{proof}

The criterion in Lemma~\ref{extend} is analogous to the central support criterion for projections in a von Neumann algebra \cite[Lemma~5.1.8 and Proposition~5.1.9]{Pe}. For the related theory of Hermitian operators on complex Banach lattices see Kalton \cite[Theorem~5.2]{K}. The proof above works directly over the reals.

\room{12}\subsection{Ultrapowers and small rotations}\label{ultrasec}
Let \(V_\UU\) be the ultrapower of a Banach space \(V\) with respect to a free ultrafilter \(\UU\) on \(\N\). For each bounded sequence \((x_n)\) we have \(\n{[x_n]}=\lim_\UU\n{x_n}\). A uniformly bounded sequence of operators \(A_n\) on \(V\) induces the operator \([A_n]\) given by \([x_n]\mapsto[A_nx_n]\), of norm \(\lim_\UU\n{A_n}\). If \(V\) is uniformly convex, so is \(V_\UU\). For both facts see \cite[\S2.3, before and after Lemma~2.7]{CD}. If \(V\) is almost transitive, \(V_\UU\) is transitive \cite[remark on p.~479]{GJK}, \cite[\S1.8, Fact~1.6]{CFR}.

For a nonzero real Banach space \(Y\) let
\[
 \Pi(Y)=\{(x,\phi)\in S_Y\times S_{Y^*}:\phi(x)=1\}.
\]
The elements of \(\Pi(Y)\) are called \emph{norming pairs}. Following Mart\'in's lecture notes \cite[Definitions~1.1.4 and~1.1.8]{MaNotes}, we define the \emph{spatial numerical range} and the \emph{numerical radius} of \(B\in\Op(Y)\) by
\[
 V(B)=\{\phi(Bx):(x,\phi)\in\Pi(Y)\},\qquad
 v(B)=\sup_{\lambda\in V(B)}|\lambda|.
\]

\begin{lemma}\label{num}
For \(B\in\Op(Y)\) we have
\[
\begin{aligned}
 B\in\gr(Y)
 &\iff V(B)=\{0\}\\
 &\iff \text{for each }x\in S_Y\text{ there is a }\phi_x\text{ with }
        (x,\phi_x)\in\Pi(Y)\text{ and }\phi_x(Bx)=0.
\end{aligned}
\]
\end{lemma}
For the first equivalence see Rosenthal \cite[Theorem~1.4]{Ro} and Mart\'in \cite[Proposition~2.1]{Ma}. The second follows from \cite[Theorem~2.1 and Remark~2]{LP} applied to \(B\) and \(-B\).

\begin{lemma}[Small rotations]\label{smallrot}
Let \(V\) be a real Banach space and \(\UU\) a free ultrafilter on \(\N\). If \(T_n\in \iso(V)\) and \(0<a_n=\n{T_n-I}\to0\), then
\[
               B=\left[\frac{T_n-I}{a_n}\right]\in\gr(V_\UU)
               \qquad\text{and}\qquad \n B=1.
\]
\end{lemma}
\begin{proof}
Put \(B_n=(T_n-I)/a_n\). Clearly \(\n B=1\). Given \(x\in S_{V_\UU}\), write \(x=[x_n]\) with \(\n{x_n}=1\), and choose \(\phi_n\in S_{V^*}\) with \(\phi_n(x_n)=1\). Then \(\phi([y_n])=\lim_\UU\phi_n(y_n)\) is a norm-one functional with \(\phi(x)=1\).

Both \(\operatorname{Re}\phi_n((T_n-I)x_n)\) and \(\operatorname{Re}\phi_n((T_n^{-1}-I)x_n)\) are nonpositive. Since
\[
 (T_n-I)+(T_n^{-1}-I)=T_n^{-1}(T_n-I)^2,
\]
their sum is at least \(-a_n^2\). Hence
\[
       -a_n\le \operatorname{Re}\phi_n(B_nx_n)\le0 .
\]
It follows that \(\operatorname{Re}\phi(Bx)=0\). The last assertion of Lemma~\ref{num} completes the proof.
\end{proof}

\room{10}\begin{proposition}[Positivity of the isometry separation constant]\label{gap}
Let \(X\) be an infinite-dimensional reflexive real Banach lattice with \(\gr(X)=\{0\}\). Suppose that either \textup{(TR)} \(X\) is transitive and has a weak unit, or \textup{(ATH)} \(X\) is almost transitive and isomorphic to a Hilbert space. Then \(\gr(X_\UU)=\{0\}\) for every free ultrafilter \(\UU\) on \(\N\). Consequently,
\begin{equation}\label{eq:gap}
              \n{T-S}\ge\delta=\is(X)>0\qquad(T,S\in\iso(X),\ T\ne S).
\end{equation}
\end{proposition}
\begin{proof}
In case \(\mathrm{(TR)}\), transitivity and reflexivity give superreflexivity by \cite[Theorem~2.1]{CS98}. In case \(\mathrm{(ATH)}\), the isomorphism to a Hilbert space gives superreflexivity. In both cases almost transitivity now gives uniform convexity by \cite[\S II]{Finet}. Also \(X\) cannot be isometric to a Hilbert space, since rotations in a two-dimensional plane would give a nonzero element of \(\gr(X)\).

Fix a free ultrafilter \(\UU\) on \(\N\), put \(Y=X_\UU\), and identify \(X\) with its diagonal copy in \(Y\). The lattice operations on \(Y\) are defined coordinatewise \cite[\S9]{JL}. By \S\ref{ultrasec}, \(Y\) is transitive and uniformly convex. Hence \(X\) and \(Y\) are reflexive and their norms are order continuous.

\lead{Case \(\mathrm{(ATH)}\).}An equivalent Hilbert norm \(\n{\cdot}_H\) on \(X\) gives the equivalent Hilbert norm \(\lim_\UU\n{z_n}_H\) on \(Y\) by the parallelogram identity. If \(\gr(Y)\ne\{0\}\), then \cite[Theorem~1.5(iii)]{complex} implies that \(Y\) is isometric to a Hilbert space. The same holds for its diagonal subspace \(X\), a contradiction. The absence of a weak unit assumption in \cite[Theorem~1.5(iii)]{complex} is essential here.

\lead{Case \(\mathrm{(TR)}\).}We will use the weak unit of \(X\) only in the last step of this case.

\lead{The projection onto the diagonal copy.}Since \(X\) is reflexive, there exists a positive contractive projection \(R\) of \(Y\) onto \(X\) given by
\[
                 R[z_n]=\mathrm{weak}\text{-}\lim_\UU z_n .
\]
Indeed, \(\phi\mapsto\lim_\UU\phi(z_n)\) is an element of \(X^{**}\) of norm at most \(\n{[z_n]}\). It is positive if \([z_n]\ge0\), since in this case we can take \(z_n\ge0\). Clearly \(R\) fixes every constant sequence. By Lemma~\ref{off}, \(RC|_X\in\gr(X)\) for every \(C\in\gr(Y)\). Thus
\begin{equation}\label{eq:diagonal}
                         RC|_X=0 \qquad(C\in\gr(Y)).
\end{equation}

\lead{Two disjoint bands.}Take disjoint positive unit vectors \(x,y\in X\). These exist by Lemma~\ref{rep}, since \(\dim X\ge2\). Denote by \(P,Q\) the projections onto the bands \(\{x\}^{dd},\{y\}^{dd}\) generated by \(x,y\), respectively, in \(Y\). We claim that
\begin{equation}\label{eq:twobands}
                        QBP=0\qquad (B\in\gr(Y)).
\end{equation}

Fix \(B\in\gr(Y)\). For arbitrary band projections \(F\le P\) and \(H\le Q\) on \(Y\), Lemma~\ref{off} gives \(HBF+FBH\in\gr(Y)\). Apply \eqref{eq:diagonal} to this operator at \(x\). Since \(Hx=0\), we obtain \(RHBFx=0\).

Fix \(F\) and put \(z=QBFx\). Then \(RHz=0\) for every \(H\le Q\). Taking successively the projections onto the bands generated by \(z^+\) and by \(z^-\) we get \(Rz^+=Rz^-=0\). In particular \(R|z|=0\). Let \(v=|z|\wedge y\). By positivity \(Rv=0\), whence
\[
                1=\n{R(y-v)}\le\n{y-v}\le\n y=1 .
\]
It follows that \(v=0\). Indeed, if \(v\ne0\), the distinct unit vectors \(y-v,y\) would have a midpoint of norm one. Thus \(z\perp y\), and \(z=0\) since \(z\in\{y\}^{dd}\).

We have proved that \(QBFx=0\) for every \(F\le P\). The linear span of these \(Fx\)'s is dense in \(PY\). To see this, apply Lemma~\ref{rep} on \(PY\) with weak unit \(x\). Then \(x=\one\), and the \(Fx\)'s include all indicator functions, since band projections on \(PY\) extend by zero to \(Y\). This proves \eqref{eq:twobands}.

\lead{Use of transitivity.}Suppose now that \(\gr(Y)\ne\{0\}\). By \eqref{eq:twobands} and Lemma~\ref{extend} there exists a band projection \(W\ge P\) commuting with every \(B\in\gr(Y)\) and satisfying \(QW=0\). In particular \(Wx=x\) and \(Wy=0\).

Let \(u\) be a normalized weak unit of \(X\). Take \(T\in \iso(X)\) such that \(Tu=x\) and let \(\widehat T\) act by \(T\) in every coordinate of \(Y\). By Lemma~\ref{comm}, \(\widehat T^{-1}W\widehat T\) is a band projection. It fixes \(u\), hence also \(a\wedge nu\) for each \(a\in X_+\) and \(n\in\N\). Since \(a\wedge nu\to a\) in \(X\), it fixes every element of \(X\). As \(\widehat T X=X\), \(W\) fixes \(X\), contrary to \(Wy=0\).

In both cases we have proved that \(\gr(Y)=\{0\}\). If \(\is(X)=0\), there would exist a sequence of rotations \(T_n\ne I\) with \(\n{T_n-I}\to0\). Lemma~\ref{smallrot} would then give \(B\in\gr(Y)\) with \(\n B=1\), a contradiction. This proves \eqref{eq:gap}.
\end{proof}

\begin{remark}[The weak unit in the ultrapower]\label{difat}
Let \(X\) be an infinite-dimensional real Banach lattice with order-continuous norm and a weak unit \(u\), and let \(\UU\) be a free ultrafilter on \(\N\). Then \(Y=X_\UU\) has no weak unit. The argument in case \(\mathrm{(TR)}\) of Proposition~\ref{gap} uses \(u\) only as a weak unit of \(X\). Take a disjoint sequence of positive unit vectors \(e_k\) in \(X\), for instance normalized indicators in the representation of Lemma~\ref{rep}. For each \(a\in X_+\), \(\n{a\wedge e_k}\to0\) by order continuity, since the restrictions of \(a\) to the unions of the tail supports decrease to zero. Given \([a_n]\ge0\) in \(Y\), take \(a_n\ge0\) and choose \(k(n)\) with \(\n{a_n\wedge e_{k(n)}}<1/n\). Then \([e_{k(n)}]\) is a positive unit vector disjoint from \([a_n]\). This explains why we could not simply apply \cite[Theorem~1.5(i)]{complex} to \(Y\).
\end{remark}

For nonzero real \(L_p(\mu)\), \(1\le p<\infty\), \(p\ne2\), Cabello S\'anchez \cite[Proposition~1.3]{CS} proved that \(\n{T-I}>\sqrt2\) for every rotation \(T\ne I\). In particular, \(\is(L_p(\mu))\ge\sqrt2\). See also \cite[\S2.4, Comments~(3)--(4)]{CFR}. His proof uses the Banach--Lamperti characterization of rotations on $L_p(\mu)$. Here we have no reason to assume that rotations preserve disjointness.

In the proof of \cite[Theorem~6.3]{K93}, Kalton shows that if the kernel of his auxiliary positive operator \(P\) has a nonzero nonatomic part on a set of positive measure, then the domain contains a complemented sublattice lattice-isomorphic to \(L_2[0,1]\). In the case \textup{(ATH)}, after the reduction in \S\ref{reduction}, Lemma~\ref{weighthilb} and the nonatomicity of the measure in the Cantor set representation imply that \(X\) itself is lattice-isomorphic to \(L_2[0,1]\). Thus we cannot exclude this alternative. Proposition~\ref{gap} allows us to apply Proposition~\ref{rows} directly to the rotations.

\room{6}
\subsection{Disjoint vectors and proof of Theorem~\ref*{A}}\label{endfirst}
In the usual proof that $L_p[0,1]$, $1<p<\infty$, $p\ne2$, is not transitive, one uses the fact that every rotation preserves disjointness \cite[Theorem~3.1]{Lam}. In particular, a vector disjoint from a nonzero vector cannot be taken by a rotation to a function of full support. For a sum of $N$ disjointness-preserving operators we consider what a single rotation can do to $N+1$ disjoint vectors.

\begin{proposition}\label{disjoint}
Let $X$ be a separable real Banach function lattice on a probability space $(\Om,\Sigma,\mu)$, with $\one\in X$. Suppose that for some $N\in\N$, $X$ contains $N+1$ pairwise disjoint nonzero vectors and every $T\in\iso(X)$ is a sum of at most $N$ disjointness-preserving linear operators. Then $X$ is not transitive.
\end{proposition}
\begin{proof}
Suppose that $X$ is transitive, and choose pairwise disjoint $f_1,\ldots,f_{N+1}\in S_X$. For every $T\in\iso(X)$ we have
\begin{equation}\label{eq:nocommon}
                       \bigwedge_{i=1}^{N+1}|Tf_i|=0.
\end{equation}
Indeed, write $T=\sum_{j=1}^N L_j$, where each $L_j$ preserves disjointness. For each $j$ the functions $L_jf_1,\ldots,L_jf_{N+1}$ are pairwise disjoint. Thus at almost every point at most $N$ of the functions $Tf_1,\ldots,Tf_{N+1}$ can be nonzero.

We show by induction that for each $1\le k\le N+1$ there exists $T\in\iso(X)$ such that
\begin{equation}\label{eq:common}
                       \bigwedge_{i=1}^{k}|Tf_i|\ne0.
\end{equation}
This is clear for $k=1$. Suppose that \eqref{eq:common} holds for some $T\in\iso(X)$ and $k\le N$. By continuity of the lattice operations, \eqref{eq:common} continues to hold throughout a neighborhood $\mathcal V$ of $T$ open in the strong operator topology on $\iso(X)$.

Since $X$ is separable, $\iso(X)$ with the strong operator topology is a Polish group. Indeed, it is a closed subgroup of the group of all surjective isometries of the metric space $X$ with the topology of pointwise convergence (see \cite[\S9.B, Example~9]{Kec95}). Its action on the Polish space $S_X$ is continuous and, by assumption, transitive. Thus the orbit of $f_{k+1}$ is all of $S_X$. By Effros's theorem in the form given in \cite[Theorem~22.1(a), (iii)$\Rightarrow$(i)]{Kec10}, the set
\[
                         \{Sf_{k+1}:S\in\mathcal V\}
\]
is open in $S_X$. Unit vectors of full support are dense in $S_X$, since we can add a small positive constant on the zero set of any unit vector and normalize. Hence we can choose $S\in\mathcal V$ such that $Sf_{k+1}$ has full support. Since $S\in\mathcal V$, the meet of $|Sf_1|,\ldots,|Sf_k|$ is still nonzero. Thus
\[
           \left(\bigwedge_{i=1}^k |Sf_i|\right)\wedge |Sf_{k+1}|\ne0.
\]
This completes the induction. At $k=N+1$ a single rotation satisfies \eqref{eq:common} for all $N+1$ vectors, contradicting \eqref{eq:nocommon}.
\end{proof}

\begin{proof}[\phantomsection\label{proofreal}\textbf{Proof of Theorem~\ref{A}}]
Suppose that $X$ is a separable, reflexive,  transitive real Banach lattice that is not linearly isometric to a Hilbert space (as in case \textup{(TR)} of \S\ref{reduction}). By Lemmas~\ref{normalized} and~\ref{binary}, we may use the representation on $\Om=\{0,1\}^{\N}$ with a nonatomic probability measure.  By  \S\ref{reduction} the norm of $X$ is uniformly convex and uniformly smooth, and by Proposition~\ref{gap} we have $\delta:=\is(X)>0$.

Thus, by Theorem~\ref{finiteDPO}, every rotation $T\in\iso(X)$ is a sum of at most $N$ disjointness-preserving operators, where  $N=\lfloor36/\delta^2\rfloor$. By nonatomicity  we can choose $N+1$ pairwise disjoint subsets of $\Om$ of positive measure. Their characteristic functions are pairwise disjoint nonzero vectors in $X$. Thus, by Proposition~\ref{disjoint}, $X$ is not transitive, a contradiction.
\end{proof}

\newsec{\weighttitle}{weight}
Our aim is to change the measure so that \(T^{-1}\) is the Hilbert space adjoint of \(T\) for every rotation \(T\). For this we need a representation in which compositions of rotations correspond to products of matrices. We first use Proposition~\ref{rows} to obtain a simultaneous representation for the members of a countable subgroup of \(\iso(X)\).

We call a function \(\epsilon:\Om=\{0,1\}^{\N}\to\{-1,1\}\) a \emph{cylinder sign} if its value depends on only finitely many coordinates. Each cylinder sign induces a rotation \(M_\epsilon f=\epsilon f\). Let \(\Gamma\) be a countable subgroup of \(\iso(X)\) containing all these rotations.

The partial bijections in Proposition~\ref{rows} associated with the rotations \(T\in\Gamma\) generate an equivalence relation \(\cE\) on \(\Om\). The equivalence class \(C(t)\) consists of \(t\) and the images of \(t\) under all finite compositions of these partial bijections and their inverses for which \(t\) belongs to the domain. In particular, \(C(t)\) is countable.

A subset of \(\Om\) is \emph{saturated} if it is a union of equivalence classes. The \emph{saturation} of a null set \(Z\) is the union of the classes meeting \(Z\). It is still null, since it is the union of \(Z\) and its images under the countably many compositions above, each restricted to its domain. All these maps preserve null sets by Lemma~\ref{graph}.

\room{16}\begin{lemma}[A simultaneous representation on countable classes]\label{matrices}
Let \(X\) satisfy the hypotheses of Proposition~\ref{rows}, and let \(\Gamma\) be a countable subgroup of \(\iso(X)\) containing all cylinder signs. Let \(\delta=\is(X)>0\) and put \(N=\lfloor36/\delta^2\rfloor\). Then there exists a countable family of partial bimeasurable bijections \(\psi_j:D_j\to E_j\), common to all \(T\in\Gamma\), whose graphs partition \(\cE\) modulo null sets. Both \(\psi_j\) and \(\psi_j^{-1}\) preserve null sets. Further, for every \(T\in\Gamma\) there exist measurable weights \(u_{T,j}\) on \(D_j\) such that, for each \(f\in X\),
\[
 (Tf)(t)=\sum_{j:\,t\in D_j} u_{T,j}(t)f(\psi_j(t))
        =\sum_{s\in C(t)}a_T(t,s)f(s)
 \quad\text{a.e.},
\]
where \(a_T(t,\psi_j(t))=u_{T,j}(t)\). In particular,
\[
 T f=\sum_j L_{T,j} f,\qquad\text{where}\ \ \  L_{T,j}f=\one_{D_j}u_{T,j}(f\circ\psi_j),
\]
with the terms extended by zero off \(D_j\). Each \(L_{T,j}\) is a disjointness-preserving contraction, and the series converges unconditionally in \(X\) for every \(f\in X\).

There is a single saturated null set outside which the following assertions hold on every equivalence class \(C\).
\begin{itemize}
\setlength{\itemsep}{2pt}\setlength{\parskip}{0pt}
\item For each \(T\in\Gamma\), every row and column of \((a_T(t,s))_{t,s\in C}\) has at most \(N\) nonzero entries.
\item For \(T,U\in\Gamma\) and \(t,s\in C\) we have
\begin{equation}\label{eq:group}
 a_{TU}(t,s)=\sum_{z\in C}a_T(t,z)a_U(z,s),\qquad a_I(t,s)=\one_{\{t=s\}}.
\end{equation}
\item For every cylinder sign $\epsilon$, the matrix of $M_\epsilon$ on $C$ is diagonal, with
\[
 a_{M_\epsilon}(t,s)=\epsilon(t)\one_{\{t=s\}}\qquad(t,s\in C).
\]
\item For all $T\in\Gamma$ and $t,s\in C$,
\begin{equation}\label{eq:link}
 a_T(t,s)\ne0\quad\Longrightarrow\quad
 \delta^2/36\le a_T(t,s)a_{T^{-1}}(s,t)\le1 .
\end{equation}
\end{itemize}
\end{lemma}

\begin{proof}
Enumerate the partial bijections defining \(\cE\), including all finite compositions. From the domain of each map remove the points at which it agrees with an earlier map. The sets removed are measurable, since equality of two images can be tested coordinate by coordinate. The resulting restrictions \(\psi_j\) have disjoint graphs and cover \(\cE\).

For each \(T\in\Gamma\), put \(a_T(t,s)=a_i(t)\) if \(t\in A_i\) and \(s=\phi_i(t)\) in Proposition~\ref{rows}, and put \(a_T(t,s)=0\) otherwise. The graphs for a fixed \(T\) are disjoint. On each \(D_j\) the coefficient \(u_{T,j}(t)=a_T(t,\psi_j(t))\) is measurable by the same coordinate test. Proposition~\ref{rows} gives the two expressions for \(Tf\) and the bounds on the rows and columns. The exceptional set for the formula for \(Tf\) may depend on \(f\).

For fixed \(T\) and \(f\), the nonzero terms at almost every \(t\) are the nonzero \((L_i f)(t)\) of Theorem~\ref{weightedform}, up to order. Thus each summand defines a disjointness-preserving contraction. The sum of the absolute values is bounded by \(N\max_i|L_i f|\in X\). Order continuity gives unconditional convergence in \(X\).

To prove the matrix identities it suffices to use the formulas for the characteristic functions \(\one_D\) of cylinders \(D\) and for \(U\one_D\), \(U\in\Gamma\). Fix representatives of these functions, the partial bijections, and the weights. By countability one null set \(Z\) suffices for all these evaluations, the inverse identities, the bounds in \eqref{eq:entries}, and the multiplicity bounds of Proposition~\ref{rows}. Include in \(Z\) the exceptional sets on both axes.

We discard every equivalence class meeting $Z$. To see why, fix a remaining class $C$, $t\in C$, and $T,U\in\Gamma$. For every cylinder $D$ we have
\[
 \bigl(T(U\one_D)\bigr)(t)
   =\sum_{z\in C}a_T(t,z)(U\one_D)(z).
\]
To apply Proposition~\ref{rows} to $U\one_D$ at each point $z$ occurring in this sum, we need $z\notin Z$. The condition $t\notin Z$ alone would not guarantee this. But every such $z$ belongs to $C$, and we have discarded all classes meeting $Z$. Thus, comparing the formulas for $(TU)\one_D$ and $T(U\one_D)$, we obtain
\[
 \sum_{s\in C\cap D}a_{TU}(t,s)
   =\sum_{s\in C\cap D}\sum_{z\in C}a_T(t,z)a_U(z,s).
\]
For fixed \(t,T,U\) only finitely many \(s\) can contribute on either side, independently of \(D\). Indeed, take \(F\) to be the union of the support of row \(t\) of \(a_{TU}\) and the supports of rows \(z\) of \(a_U\) for which \(a_T(t,z)\ne0\). This is a union of at most \(N+1\) sets with at most \(N\) points each.

For each $s\in F$ we can choose a cylinder $D$ such that $D\cap F=\{s\}$. The preceding equality then gives the first identity in \eqref{eq:group} at $s$. For $s\in C\setminus F$ both sides of that identity vanish.

The same argument applied to \(I\one_D=\one_D\) and \(M_\epsilon\one_D=\epsilon\one_D\) gives the two diagonal matrices. Comparing the two formulas for \(T^{-1}\one_D\), one obtained from \(T\) and the other from \(T^{-1}\) in Proposition~\ref{rows}, gives
\[
 a_{T^{-1}}(\phi_i(t),t)=b_i(\phi_i(t))\qquad(t\in A_i).
\]
Thus \eqref{eq:link} follows from \eqref{eq:entries}.
\end{proof}

\lead{Why the sum may be infinite.}Take \(X=L_4(\Om,\mu)\) with the fair product measure. Then \(\is(X)>0\) by \cite[Proposition~1.3]{CS}. For each finite \(F\subset\N\) let \(\tau_F\) flip the digits in \(F\). Let \(\Gamma\) be generated by the cylinder signs, the compositions with the \(\tau_F\), and the rotation \(T\) defined by
\[
 (Tf)(t)=f(\tau_{\{k+1\}}(t))\quad\text{if }t_1=\cdots=t_{k-1}=0,\ t_k=1.
\]
Indeed, on the cylinder where the first \(1\) occurs in position \(k\), flipping digit \(k+1\) preserves the cylinder and its measure. The resulting transformation is an involution off the null set consisting of the zero sequence.

The maps \(\tau_F\) form a common family for \(\Gamma\). No finite family suffices, since the points \(\tau_F(t)\) are all distinct and can be distinguished by testing on the countable family of cylinders. For \(T\) the coefficient of \(f\circ\tau_{\{k+1\}}\) is the indicator of the cylinder on which the first \(1\) occurs in position \(k\). Thus infinitely many summands are nonzero operators, although only one term occurs at each nonzero \(t\).

\room{9}\lead{Kalton's measure \(\pi_P\).}For \(T\in\Gamma\) let \(P\) be the operator associated with \(T\) and \(S=(T^{-1})^*\) in Section~\ref{verify}. Kalton \cite[\S5]{K93} puts \(\pi_P(E)=\int P\one_E\,d\mu\). Under the hypotheses of \cite[Theorem~6.1]{K93} he proves that \(\pi_P\) dominates the measure on the domain. Here we have equality. Indeed, summing the integral identity following Lemma~\ref{graph} with \(F=E\cap B_j\) gives
\[
 \pi_P(E)=\int_E \sum_{t\in C(s)}
       a_{T^{-1}}(s,t)a_T(t,s)\,d\mu(s)=\mu(E),
\]
where \(C(s)\) is the class of \(s\). The sum is the diagonal entry of \(T^{-1}T\) by \eqref{eq:group}. Each nonzero summand is at least \(\delta^2/36\) by \eqref{eq:link}. This also explains the bound in Proposition~\ref{rows}.

\begin{lemma}[An initial choice of measure]\label{weighthilb}
Let $X$ be a real Banach function lattice on a finite measure space $(\Om,\Sigma,\mu)$ with $\one\in X$. If $X$ is isomorphic to a Hilbert space, then there exists a finite measure $\lambda$ mutually absolutely continuous with $\mu$ such that for some $K\ge1$
\begin{equation}\label{equivalent}
 X=L_2(\lambda)\quad\text{as sets},\qquad
 \n f_X\le\n f_{L_2(\lambda)}\le K\n f_X\qquad(f\in X).
\end{equation}
\end{lemma}
\begin{proof}
Choose an inner product $b_0$ with $\n f_X^2\le b_0(f,f)\le K^2\n f_X^2$. Average $b_0(\epsilon f,\epsilon g)$ over each finite subgroup of the sign multipliers. By compactness of the product of the intervals $[-K^2\n f_X\n g_X,K^2\n f_X\n g_X]$, these averages, directed by inclusion of the subgroups, have a pointwise cluster point $b$. It satisfies the same bounds and is invariant under every sign, since finitely many signs generate a finite group.

Disjoint vectors are $b$-orthogonal, since a sign change can fix one and negate the other. Thus $\lambda(E)=b(\one_E,\one_E)$ is finitely additive and has the same null sets as $\mu$. Order continuity gives countable additivity, since $X$ is reflexive. Orthogonality now gives $b(f,f)=\int f^2\,d\lambda$ for simple $f$. These are dense in both spaces, and convergence in either norm implies convergence in measure, so their completions agree as function spaces.
\end{proof}

We now express the change of variables on each active rectangle in terms of the measure $\lambda$ of Lemma~\ref{weighthilb}. Fix $T\in\Gamma$, and let $A\times B$ be one of its active rectangles in Proposition~\ref{rows}. Let $\phi:A\to B$ be the bimeasurable bijection given by Lemma~\ref{graph}, defined modulo null sets. We call $\phi$ a \emph{partial bijection} of $\Om$ since it is a bijection between two subsets of $\Om$.

For every measurable $D\subseteq A$ put $(\lambda\circ\phi)(D)=\lambda(\phi(D))$, and let $j_\phi=d(\lambda\circ\phi)/d(\lambda|_A)$. Thus
\[
 \int_{\phi(D)} f\,d\lambda=\int_D (f\circ\phi)j_\phi\,d\lambda.
\]
By \eqref{eq:joint}, for $t\in A$ the only $s\in B$ for which $a_T(t,s)$ can be nonzero is $s=\phi(t)$. On the graph $\{(t,\phi(t)):t\in A\}$ of $\phi$ we put
\begin{equation}\label{eq:B}
 B_T(t,\phi(t))=\frac{a_T(t,\phi(t))}{\sqrt{j_\phi(t)}}
              =\frac{a(t)}{\sqrt{j_\phi(t)}},
\end{equation}
where $a$ is the weight function in \eqref{eq:joint}. We do this for every active rectangle of $T$ and put $B_T(t,s)=0$ outside the union of these graphs.

Two partial bijections agreeing on a measurable set have the same derivative there almost everywhere, since their image measures agree on all its measurable subsets. The chain rule gives $j_{\psi\circ\phi}=(j_\psi\circ\phi)j_\phi$, and in particular $j_{\phi^{-1}}(\phi(t))=1/j_\phi(t)$. Thus all terms of \eqref{eq:group} with the same endpoints have the same normalizing factor, even if their sum vanishes. There are only countably many compositions and pairs of compositions to compare. Adjoining the saturations of their exceptional sets to the one in Lemma~\ref{matrices}, we obtain on each remaining class $C$
\begin{equation}\label{eq:Bgroup}
 B_{TU}=B_TB_U,\qquad B_I=I .
\end{equation}
Each column has finite support by Lemma~\ref{matrices}. Thus the matrices act on finitely supported vectors.

Our next lemma determines the squared lengths of the coordinate vectors in a new inner product. We use the observation that a contractive projection on an inner product space has its kernel prescribed by its range (compare \cite[Lemma~1]{FH}). A rank-one projection $x\mapsto\ell(x)z$ with $\ell(z)=1$ is contractive with respect to an inner product $q$ if and only if
\[
 q(z,x)=q(z,z)\ell(x)\qquad\text{for every }x.
\]
For each finite family of rank-one projections arising in the proof below, we shall construct an inner product $q$ on the span of their ranges for which this identity holds simultaneously for all the projections in the family.

\begin{lemma}[A common weight]\label{cycleslemma}
Let $X$ be a uniformly convex and uniformly smooth real Banach lattice represented as in Lemma~\ref{rep} on $\Om=\{0,1\}^{\N}$ with a completed Borel probability measure $\mu$. Suppose $\is(X)>0$ and $X$ is isomorphic to a Hilbert space. Choose $\lambda,K$ as in Lemma~\ref{weighthilb} and a countable subgroup $\Gamma$ of $\iso(X)$ containing all cylinder signs. Then there exists a measurable function $h$ with $1\le h\le K^4$ such that, outside one saturated null set, we have on every class $C$
\begin{equation}\label{eq:weights}
 h(t)B_T(t,s)=h(s)B_{T^{-1}}(s,t)
 \qquad(T\in\Gamma,\ t,s\in C).
\end{equation}
\end{lemma}
\begin{proof}
First, for the coordinate vector $e_s$ in $\ell_2(C)$,
\begin{equation}\label{column}
 K^{-1}\le\n{B_Te_s}_2\le K .
\end{equation}
Fix $T\in\Gamma$, and let $(A_j\times B_j)_{j\in\mathcal I_T}$ be the countable family of active rectangles of Proposition~\ref{rows}. By that proposition, almost every $s\in\Om$ belongs to at most $N=\lfloor 36/\delta^2\rfloor$ of the sets $B_j$. Almost every $s$ belongs to at least one of them. Indeed, the formula for $T^{-1}$ applied to $T\one$ gives
\[
 1=\sum_{j:\,s\in B_j} b_j(s)(T\one)(\phi_j^{-1}(s))
 \quad\text{for almost every }s\in\Om.
\]
For each $F\subseteq\mathcal I_T$ with $1\le |F|\le N$ put
\[
 E_F=\{s\in\Om:\{j\in\mathcal I_T:s\in B_j\}=F\}
     =\left(\bigcap_{j\in F}B_j\right)\setminus
       \bigcup_{j\in\mathcal I_T\setminus F}B_j.
\]
The set of indices at $s$ must equal $F$. Thus $E_F$ and $E_G$ are disjoint even when $F$ is a proper subset of $G$. There are only countably many such measurable sets, and those of positive $\lambda$-measure partition $\Om$ modulo null sets.

Fix one such $F$. If $f\in X$ is supported on $E_F$, only the terms with $j\in F$ can contribute to $Tf$, since $E_F\cap B_j=\varnothing$ for $j\notin F$. For $j\in F$ all the sets $B_j$ contain $E_F$. Since the rectangles $A_j\times B_j$ are pairwise disjoint, so are the sets $A_j$, $j\in F$. Squaring the formula for $Tf$ gives no cross terms. In the $j$-th integral we put $s=\phi_j(t)$, so the squared coefficient becomes $|a_j(t)|^2/j_{\phi_j}(t)=|B_T(t,s)|^2$ by \eqref{eq:B}. Hence
\[
 \n{Tf}_{L_2(\lambda)}^2
 =\sum_{j\in F}\int_{A_j}|a_j(t) f(\phi_j(t))|^2\,d\lambda(t)
 =\int_{E_F} |f(s)|^2\n{B_T e_s}_2^2\,d\lambda(s).
\]
Since $K^{-1}\n f_{L_2(\lambda)}\le\n{Tf}_{L_2(\lambda)}\le K\n f_{L_2(\lambda)}$ by \eqref{equivalent}, taking $f$ to be the characteristic function of an arbitrary measurable subset of $E_F$ gives \eqref{column} almost everywhere on $E_F$. There are only countably many such sets $E_F$ for each $T\in\Gamma$, and $\Gamma$ is countable, so we may again discard one saturated null set.

Fix a class $C$. For each $i=(T_i,s_i)\in\Gamma\times C$ put
\[
 z_i=B_{T_i}e_{s_i},\qquad \ell_i(x)=(B_{T_i^{-1}}x)(s_i),\qquad
 c_{ij}=\ell_i(z_j)=B_{T_i^{-1}T_j}(s_i,s_j).
\]
We seek numbers $d_i$ satisfying
\begin{equation}\label{eq:lengths}
 1\le d_i\le K^4,\qquad d_i c_{ij}=d_j c_{ji}\quad(i,j\in\Gamma\times C).
\end{equation}
The point of indexing the vectors by both the rotation and the coordinate is that these equations are unchanged when all $T_i$ are multiplied on the left by the same rotation in $\Gamma$.

\lead{Finite systems.}Fix a nonempty finite set of indices $F$. On $M=\spn\{z_i:i\in F\}$ consider the reflections
\[
 R_i x=x-2\ell_i(x)z_i=B_{T_i}D_{s_i}B_{T_i^{-1}}x\qquad(i\in F),
\]
where $D_{s_i}$ changes the sign of coordinate $s_i$ alone. Each product $R$ of these reflections takes $z_j$ to $B_W e_{s_j}$ for some $W\in\Gamma$. Indeed, at each step a cylinder sign agrees with $D_{s_i}$ on the finitely supported vector to which it is applied. Thus $K^{-1}\le\n{Rz_j}_2\le K$ by \eqref{column}. Choosing a basis among the $z_j$ shows that the group on $M$ is bounded, including its inverses. Hence its closure is a compact group.

Average $K^2\langle\cdot,\cdot\rangle_{\ell_2(C)}$ over this group closure with normalized Haar measure. For the resulting inner product $q$ we have $1\le d_i=q(z_i,z_i)\le K^4$. The projection $(I-R_i)/2$ is $q$-orthogonal, so
\[
 d_i c_{ij}=q(z_i,z_j)=d_j c_{ji}\qquad(i,j\in F).
\]

\lead{The greatest solution.}By compactness of $[1,K^4]^{\Gamma\times C}$, the entire system \eqref{eq:lengths} has a solution. Since every $d_i$ is positive, feasibility implies that either $c_{ij}=c_{ji}=0$ or $c_{ij}$ and $c_{ji}$ have the same nonzero sign. In the latter case $d_i=(c_{ji}/c_{ij})d_j$ and the multiplier is positive. Taking the supremum over all solutions on each side preserves this equality. Thus the coordinatewise supremum is itself a solution, the greatest one. By the symmetry noted above, this greatest solution satisfies $d_{(T,s)}=d_{(I,s)}$ for every $T\in\Gamma$. Put $h(s)=d_{(I,s)}$. Taking $i=(I,t)$ and $j=(T,s)$ gives \eqref{eq:weights}.

\lead{Measurability.}Starting at $s$, enumerate $\Gamma\times C$ measurably, beginning with $(I,s)$. Use all finite compositions of the partial bijections and their inverses, using $s$ itself outside each domain. Repetitions cause no problem since repeated indices have equal unknowns in \eqref{eq:lengths}. Each $c_{ij}$ is measurable in $s$, since it is obtained by evaluating a measurable coefficient on countably many measurable graphs and is zero off them. For each $a\in\R$, the set of coefficient arrays for which \eqref{eq:lengths} admits a solution with $d_1\ge a$ is closed in the product topology. Indeed the joint conditions on the array and the unknowns are closed. Projection onto the array coordinate is a closed map because the other factor $[1,K^4]^{\N}$ is compact. Since the greatest solution attains the supremum of its first coordinate, the inverse image of this closed set under $s\mapsto(c_{ij}(s))$ is exactly $\{h\ge a\}$ on the remaining set. Set $h=1$ on the discarded null set.
\end{proof}

\room{13}\begin{proposition}[An invariant Hilbert norm]\label{weightprop}
Let $X$ be a uniformly convex and uniformly smooth real Banach function lattice on $\Om=\{0,1\}^{\N}$ with a completed Borel probability measure $\mu$, represented as in Lemma~\ref{rep}. Suppose that $\is(X)>0$ and that $X$ is isomorphic to a Hilbert space. Choose $\lambda,K$ as in Lemma~\ref{weighthilb}. Then there exists a measurable function $h$ with $1\le h\le K^4$ almost everywhere such that
\[
 \int |Tf|^2 h\,d\lambda=\int |f|^2 h\,d\lambda
 \qquad(T\in\iso(X),\ f\in X).
\]
\end{proposition}
\begin{proof}
Choose a countable strongly dense subgroup $\Gamma$ of $\iso(X)$ containing the cylinder signs. This is possible since $X=L_2(\lambda)$ is separable, and evaluation on a countable dense subset of $X$ embeds $\iso(X)$ into a countable product of separable metric spaces.
By Lemma~\ref{cycleslemma}, there exists a measurable $1\le h\le K^4$ satisfying \eqref{eq:weights}. For each $T\in\Gamma$, on every active rectangle $A\times B$ of Lemma~\ref{graph}, put $s=\phi(t)$. Since $j_{\phi^{-1}}(s)=1/j_\phi(t)$, substitution of \eqref{eq:B} into \eqref{eq:weights} gives
\[
 h(t)\frac{a(t)}{\sqrt{j_\phi(t)}}
   =h(s)\frac{b(s)}{\sqrt{j_{\phi^{-1}}(s)}}
   =h(s)b(s)\sqrt{j_\phi(t)}.
\]
Multiplying by $\sqrt{j_\phi(t)}$ yields
\begin{equation}\label{balance}
 h(t)a(t)=j_\phi(t)h(\phi(t))b(\phi(t)).
\end{equation}
Put $d\omega=h\,d\lambda$. Changing variables gives
\[
 \int_A a(t)f(\phi(t))g(t)\,d\omega(t)=
 \int_B f(s)b(s)g(\phi^{-1}(s))\,d\omega(s).
\]
First take $f$ supported on one of the pieces $E_F$ in the proof of Lemma~\ref{cycleslemma}. Only the finitely many rectangles indexed by $F$ contribute on either side. Summing and using Proposition~\ref{rows} gives
$\langle Tf,g\rangle_\omega=\langle f,T^{-1}g\rangle_\omega$.
The functions supported on finite unions of such pieces are dense in $L_2(\omega)$. Thus the identity holds for all $f,g\in X$. Taking $g=Tf$ proves invariance for $T\in\Gamma$. Given $T\in\iso(X)$, choose $T_n\in\Gamma$ converging strongly to $T$. By \eqref{equivalent} and $1\le h\le K^4$,
\[
 \n{T_nf-Tf}_{L_2(\omega)}\le K^3\n{T_nf-Tf}_X\longrightarrow0 .
\]
Thus $\n{Tf}_{L_2(\omega)}=\n f_{L_2(\omega)}$ for every $f\in X$.
\end{proof}

\room{10}\begin{proof}[\phantomsection\label{proofhilbert}\textbf{Proof of Theorem~\ref{H}}]
By \S\ref{reduction}, a counterexample gives a separable lattice $X$ as in case \textup{(ATH)}, with uniformly convex and uniformly smooth norm. Use Lemmas~\ref{normalized} and~\ref{binary} for its representation. Proposition~\ref{gap} gives $\is(X)>0$. By Proposition~\ref{weightprop}, $X$ admits an equivalent Hilbert norm invariant under every rotation. Almost transitivity implies that this continuous norm is constant on $S_X$. By homogeneity it is proportional to the norm of $X$, a contradiction.
\end{proof}

\lead{For Theorem~\ref{H} alone.}Use $\lambda$ from Lemma~\ref{weighthilb} in Sections~\ref{verify} and~\ref{kernels}. To bypass Section~\ref{spectral}, consider a sequence of pairs $P,Q$ as in Proposition~\ref{local} with $\n{A_2}_{2\to2}\to0$. Then $\n{PQP}_{X\to X}\le K\n{A_2}_{2\to2}\to0$. For unit vectors $x\in PX$ we have $\n{x-Qx}\ge\n{x-PQPx}\to1$ uniformly. Since $x-Qx$ is the midpoint of $x$ and $(I-2Q)x$, uniform convexity gives $\n{QP}\to0$. Thus $\n{QPQ}\to0$, so interchanging $P,Q$ gives $\n{PQ}\to0$. Since $\n{4(PQ-QP)}\to0$, separation forces the reflections to commute eventually. Then $PQ=QP$ is a projection of norm less than one, hence zero. Thus some $\eta_X>0$ suffices in place of $\delta^2/36$ throughout Section~\ref{kernels}.

\room{9}\lead{Interpolation of the maximum estimate.}Under the hypotheses of Proposition~\ref{weightprop} put \(d\omega=h\,d\lambda\). The lattices \(X\) and \(L_2(\omega)\) coincide as sets with equivalent norms, and each rotation \(T\) of \(X\) is an isometry for both norms. The sign argument in the proof of Theorem~\ref{weightedform} therefore gives the maximum estimate for the same operators \(L_j\) in both norms. For every exact positive interpolation functor \(\mathcal F\) and \(E=\mathcal F(X,L_2(\omega))\) we have
\[
             \Big\|\max_{1\le j\le N}|L_j f|\Big\|_E\le\n f_E\qquad(f\in E).
\]
Indeed, \(Gg=\max_j|L_j(g^+)|\) is positive, monotone, and sublinear by the weighted composition formula in Theorem~\ref{weightedform}. It is contractive in both norms. By Masty\l o \cite[Theorem~2.1]{Mast} it is contractive on \(E\), since the fundamental function of \(\mathcal F\) satisfies \(\psi_{\mathcal F}(1,1)\le1\). Apply this to \(|f|\), observing that \(G(|f|)=\max_j|L_j f|\).

\room{12}We now obtain a formula for the weight functions of Proposition~\ref{rows}.

\begin{corollary}[The coefficients of a rotation]\label{coefficient}
Let $X$ be a uniformly convex and uniformly smooth real Banach function lattice on $\Om=\{0,1\}^{\N}$ with a completed Borel probability measure $\mu$, represented as in Lemma~\ref{rep}. Suppose that $\delta=\is(X)>0$ and that $X$ is isomorphic to a Hilbert space. Let $d\omega=h\,d\lambda$ be as in Proposition~\ref{weightprop}. Then for each $T\in\iso(X)$ and each graph $s=\phi(t)$ of Proposition~\ref{rows}, we have for almost every $t$ in its domain
\[
 \begin{split}
       a_T(t,s)&=\sqrt{j_\phi^\omega(t)}\,O_T(t,s),
       \qquad j_\phi^\omega=\frac{d(\omega\circ\phi)}{d\omega},\\
       O_T(t,s)&=\sgn(a_T(t,s))\sqrt{a_T(t,s)a_{T^{-1}}(s,t)},
       \qquad \delta/6\le |O_T(t,s)|\le 1.
 \end{split}
\]
Put $O_T(t,s)=0$ off the graphs. Furthermore, for each countable subgroup $\Gamma$ of $\iso(X)$, after discarding a saturated null set, the matrices $O_T$, $T\in\Gamma$, define an orthogonal representation on $\ell_2(C;\R)$ for each class $C$ generated by their graphs.
\end{corollary}
\begin{proof}
By Proposition~\ref{weightprop}, $T^{-1}$ is the adjoint of $T$ in $L_2(\omega)$. Let $D\times E$ be the active rectangle corresponding to the bijection $\phi:D\to E$ and take a measurable $F\subseteq D$. By Lemma~\ref{graph},
\[
 \int_F a_T(t,\phi(t))\,d\omega(t)
 =\int_F T\one_E\,d\omega
 =\int_E T^{-1}\one_F\,d\omega
 =\int_{\phi(F)} a_{T^{-1}}(s,\phi^{-1}(s))\,d\omega(s).
\]
Changing variables and varying $F$ gives $a_T(t,s)=j_\phi^\omega(t)a_{T^{-1}}(s,t)$. This and \eqref{eq:entries} give the formulas and the bounds.

As in \eqref{eq:Bgroup}, now with $\omega$ in place of $\lambda$, the matrices satisfy $O_TO_U=O_{TU}$ and $O_I=I$. Indeed, one can first adjoin all cylinder signs to $\Gamma$, apply Lemma~\ref{matrices} and the chain rule, and then restrict the identities to the original classes. The displayed formulas and the reciprocal derivatives give $O_{T^{-1}}=O_T^{\mathsf t}$ on every remaining class. Thus $O_T^{\mathsf t}O_T=O_TO_T^{\mathsf t}=I$ on the finitely supported vectors. By density $O_T$ extends to a surjective isometry of $\ell_2(C;\R)$.
\end{proof}

If we use \(\omega\) in the duality pairing, then \((T^{-1})^*=T\). Thus the three kernels of Section~\ref{verify} constructed as in \cite[\S4]{K93} coincide. By Corollary~\ref{coefficient} the identity \(\sum_{t\in C} a_{T^{-1}}(s,t)a_T(t,s)=1\) used in computing \(\pi_P\) becomes \(\sum_{t\in C}|O_T(t,s)|^2=1\).

\begin{corollary}\label{usual}
If \(p\) is an almost transitive lattice norm on real \(L_2[0,1]\) equivalent to its usual norm, then \(p(f)^2=\int_0^1 f^2w\) for a positive weight \(w\) with \(w,1/w\in L_\infty[0,1]\).
\end{corollary}
\begin{proof}
By Theorem~\ref{H}, \(p\) comes from an inner product. If \(f,g\) are disjoint, a sign change fixes \(f\) and negates \(g\). Since it preserves \(p\), it preserves the inner product, so \(f\) and \(g\) are orthogonal. As in Lemma~\ref{weighthilb}, \(\lambda(A)=p(\one_A)^2\) defines a measure. If \(c\n f_2\le p(f)\le C\n f_2\), then \(c^2|A|\le\lambda(A)\le C^2|A|\) for every measurable \(A\). Hence its density \(w\) satisfies \(c^2\le w\le C^2\) almost everywhere. The formula for \(p\) follows first for simple functions by orthogonality and then for all \(f\) by density.
\end{proof}

\setlength{\parskip}{3pt plus 1pt minus 1pt}
\setlength{\abovedisplayskip}{8pt plus 1pt minus 2pt}
\setlength{\belowdisplayskip}{8pt plus 1pt minus 2pt}

\Needspace{5\baselineskip}
\phantomsection\label{refs}\pdfbookmark[1]{References}{references}
\begingroup\fontsize{10pt}{11pt}\selectfont
\endgroup

\bigskip
\begin{flushleft}
\small
\textsc{Department of Mathematics, Miami University, Oxford, OH 45056, USA}\\[2pt]
\textit{Email address}\quad\href{mailto:randrib@miamioh.edu}{\texttt{randrib@miamioh.edu}}
\end{flushleft}
\end{document}